\documentclass[11pt,reqno]{amsart}
\usepackage[margin=1.035in,headheight=14pt]{geometry}
\usepackage{amsmath,amssymb,amsthm}
\usepackage[T1]{fontenc}
\usepackage{tikz}
\usetikzlibrary{arrows.meta}
\usepackage{xcolor}
\usepackage{hyperref}
\hypersetup{colorlinks=true,linkcolor=blue,citecolor=blue,urlcolor=blue,filecolor=blue }
\definecolor{incoming}{RGB}{17,81,123}
\definecolor{outgoing}{RGB}{156,65,22}
\usepackage{lmodern,microtype}
\numberwithin{equation}{section}
\newtheorem{lemma}{Lemma}[section]
\newtheorem{theorem}[lemma]{Theorem}
\newtheorem{proposition}[lemma]{Proposition}
\theoremstyle{remark}
\newtheorem{remark}{Remark}[section]
\newcommand{\R}{\mathbb R}
\newcommand{\dd}{\,d}
\newcommand{\norm}[1]{\left\|#1\right\|}

\newcommand{\ang}[1]{\langle #1\rangle}

\newcommand{\supp}{\operatorname{supp}}
\theoremstyle{plain}
\newtheorem{corollary}[lemma]{Corollary}
\allowdisplaybreaks[2]
\title[Nonlinear Dirac equations on the half-line]{Nonlinear Dirac equations on the half-line:\\ Global well-posedness, sharp boundary regularity, and local recovery}
\author{Hassan Babaei}
\address{Department of Mathematical Sciences, University of Cincinnati, Cincinnati, Ohio 45221, USA}
\email{babaeihn@ucmail.uc.edu}
\author{Jerry L. Bona}
\address{Department of Mathematics, Statistics, and Computer Science, University of Illinois Chicago, Chicago, IL 60607, USA}
\email{jbona@uic.edu}
\author{Bing-Yu Zhang}
\address{Department of Mathematical Sciences, University of Cincinnati, Cincinnati, Ohio 45221, USA}
\email{zhangb@ucmail.uc.edu}
\subjclass[2020]{35Q41, 35B30, 35B65, 35L50, 35A01, 35L60}
\keywords{Nonlinear Dirac equations, boundary forcing, temporal traces, characteristic flux, Soler model, Thirring model}
\date{}
\begin{document}
\begin{abstract}
We study the initial-boundary value problem for one-dimensional nonlinear Dirac equations on the half-line with nonhomogeneous boundary data prescribed on the incoming characteristic component. For arbitrary real linear combinations of the self-phase, Thirring, and Soler cubic interactions, we establish global well-posedness for compatible data of Sobolev order $1/2<s<3/2$, together with uniform temporal $H^s$ trace estimates on finite intervals and Lipschitz continuous dependence on bounded sets of data.

For positive mass, the linear boundary solution operator gains exactly one derivative in the outgoing component in both space and time at every real Sobolev order. We prove sharpness on finite intervals and construct a causal inverse on compatible Sobolev spaces of nonnegative order. For the nonlinear problem, this gain persists for arbitrarily large data if and only if the initial outgoing profile belongs to $H^{s+1}$. For zero initial data and positive mass, the nonlinear boundary map admits a real-analytic local inverse near the origin between compatible Sobolev spaces of orders $s$ and $s+1$. In particular, arbitrarily small inputs can produce outgoing traces of exact Sobolev order $s+1$.

Finally, for massless phase interactions and global $H^s$ data, both spatial profiles and temporal traces remain uniformly bounded in time in the absence of self-phase modulation. In its presence, the optimal growth rate on bounded sets of data is $(1+T)^{\max\{1,s\}}$.
 
\end{abstract}




\maketitle
\section{Introduction}
Suppose a pulse is sent into a medium through one end and the returning
wave is measured at the same boundary. How much information about the
incident pulse can be recovered from this measurement? For the
one-dimensional Dirac system, the answer depends on the coupling
between the two characteristic components. In the absence of initial
data and interior forcing, the massless linear system produces no
returning wave. For positive mass, however, the outgoing boundary
trace determines the incident signal on every finite observation
interval.

This recovery is closely related to a regularity property of the
outgoing component. We show that the linear response to boundary
forcing gains exactly one derivative in both space and time in the
outgoing component. Consequently, recovering the incident signal
requires differentiating the measured trace once. A natural question
is whether this regularity persists in the presence of nonlinear
interactions.

The nonlinear problem raises a further question concerning the global
evolution of solutions subjected to large boundary inputs. We consider
a family of cubic nonlinearities that includes the self-phase, Thirring,
and Soler interactions. While the first two interactions contribute
only to the phases along the corresponding characteristics, the Soler
interaction allows an exchange of amplitude between the two components.
By exploiting the local conservation of charge and estimating the flux
across characteristics, we establish global well-posedness for arbitrary
compatible data in the Sobolev range $1/2<s<3/2$. We further show that
the additional regularity of the outgoing component persists for
arbitrarily large solutions, provided that its initial profile belongs
to $H^{s+1}$. For positive mass and zero initial data, sufficiently
small incident signals can also be recovered from the nonlinear
boundary measurement.



One physical setting for these questions is a periodic dielectric near Bragg resonance. In a coupled-mode approximation, the two components represent counterpropagating envelopes. 
The standard Kerr interaction corresponds, up to sign and scaling conventions, to $c=0$ and $b=2a$ in the normalization of (1.2), as in \cite[Eq.~(2.4)]{pel} and \cite{gwh}. In the linear half-line problem, the reflection coefficient $\Theta_m$ has unit modulus in the stop band $|\tau|<m$
and decays as $m/(2|\tau|)$ at high frequencies. This decay is
directly related to the gain of one derivative in the outgoing
component. Allowing arbitrary real coefficients $a$, $b$, and $c$
enables us to treat a broader class of cubic interactions.


\subsection{The equations}
Write $\Psi=(u,v)^{\mathsf T}=(\psi_1,\psi_2)^{\mathsf T}$ and $D_\pm=\partial_t\pm\partial_x$. On $x,t>0$ we consider
\begin{equation}\label{nonlinear}
\begin{aligned}
D_+u&=-imv+N_1(\Psi),& D_-v&=-imu+N_2(\Psi),\\
\Psi(x,0)&=g(x),&u(0,t)&=h(t),
\end{aligned}
\end{equation}
where $m\ge0$, $a,b,c\in\R$, $S=\bar u v+\bar v u$ and
\begin{equation}\label{N}
\begin{aligned}
N_1(\Psi)&=2i(a|u|^2+b|v|^2)u+icSv,\\
N_2(\Psi)&=2i(a|v|^2+b|u|^2)v+icSu.
\end{aligned}
\end{equation}
The two components propagate along the characteristic families
$x-t=\mathrm{constant}$ and $x+t=\mathrm{constant}$, respectively.
The backward characteristic associated with $u$ intersects the
boundary $x=0$ whenever $x<t$, whereas that associated with $v$
always intersects the initial line $t=0$. Consequently, only the
incoming component $u$ is prescribed at the boundary, while the
outgoing trace $v(0,t)$ is determined by the evolution.

The choices $(a,0,0)$, $(0,b,0)$, and $(0,0,c)$ correspond,
respectively, to the self-phase, Thirring \cite{thirring}, and
Soler \cite{soler} interactions. Our analysis also allows arbitrary
real linear combinations of these three nonlinearities. To describe
their connection with the standard spinor formulation
\cite{dirac,peskin}, consider the representation

\[
\gamma^0=\begin{pmatrix}0&1\\1&0\end{pmatrix},\qquad
\gamma^1=\begin{pmatrix}0&-1\\1&0\end{pmatrix},\qquad
\bar\Psi=\Psi^\dagger\gamma^0 .
\]
Then $\gamma^0\gamma^1=\operatorname{diag}(1,-1)$ and $\bar\Psi\Psi=S$.
For the metric $(+,-)$ the current $J^\mu=\bar\Psi\gamma^\mu\Psi$ has components $|u|^2+|v|^2$ and $|u|^2-|v|^2$. Multiplying
$(i\gamma^\mu\partial_\mu-m)\Psi=\beta J_\mu\gamma^\mu\Psi$
by $\gamma^0$ gives the cross-phase system with $b=-\beta$. The scalar right-hand side $-c(\bar\Psi\Psi)\Psi$ gives the terms proportional to $c$ in \eqref{N}. In one space dimension this interaction is also called the Gross--Neveu interaction.

\subsection{The origin of the derivative gain}
\begin{figure}[htbp]
\centering
\begin{tikzpicture}[x=1.1cm,y=1.1cm,>=Latex,font=\small]
\fill[incoming!5] (0,0)--(0,4)--(2,2)--cycle;
\draw[->] (0,0)--(4.85,0) node[right] {$x$};
\draw[->] (0,0)--(0,4.6) node[above] {time};
\draw[densely dashed,gray] (0,0)--(3.65,3.65) node[right] {$x=t$};
\draw[thin,gray,dotted] (2,2)--(4,0);
\draw[incoming,line width=1.1pt,->] (0,1.2)--(1.4,2.6) node[midway,below right] {$u$};
\draw[outgoing,line width=1.1pt,->] (1.4,2.6)--(0,4) node[midway,above right] {$v$};
\draw[outgoing,dashed] (1.4,2.6)--(2,2);
\draw[dotted] (1.4,0) node[below] {$x$}--(1.4,2.6);
\fill (1.4,2.6) circle (1.7pt) node[right=4pt,fill=white,inner sep=1.5pt] {$(x,t-x)$};
\fill[incoming] (0,1.2) circle (1.7pt) node[left=3pt] {$p=t-2x$};
\fill[outgoing] (0,4) circle (1.7pt) node[left=3pt] {reception at $t$};
\node[below left] at (0,0) {$0$};
\node[below] at (4,0) {$t$};
\end{tikzpicture}
\caption{One conversion from the incoming to the outgoing component. The segment of the backward outgoing ray above the line $x=t$ can meet an incident pulse launched after time zero. Its possible conversion sites have $0\le x\le t/2$.}\label{fig:trip}
\end{figure}
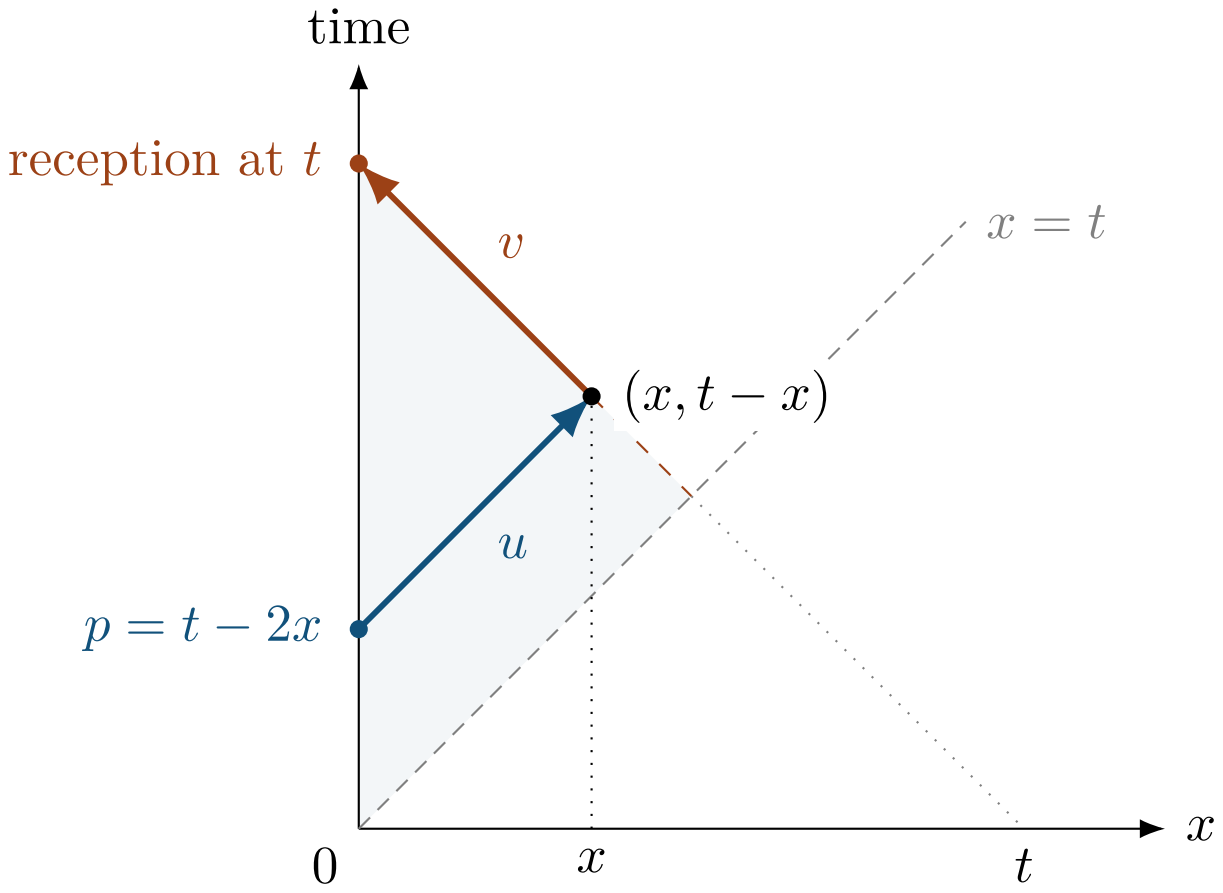

A simple calculation along characteristics provides some insight
into the origin of the additional regularity of the outgoing
component. Consider the linear problem with zero initial data and
a smooth incoming boundary datum $H$ that vanishes for negative
times. In the absence of coupling, the incoming component is given by
\[
    u^{(0)}(x,t)=H(t-x).
\]
The first contribution to the outgoing boundary trace arising from
the mass term is
\begin{equation}\label{firstreturn}
 v^{(1)}(0,t)=-im\int_0^t u^{(0)}(t-r,r)\dd r
             =-\frac{im}{2}\int_0^t H(p)\dd p .
\end{equation}
Indeed, a contribution received at time $t$ from position $x$ must have left the boundary at time $p=t-2x$. The factor $1/2$ accounts for the outward and return journeys. Figure~\ref{fig:trip} shows how earlier parts of the pulse contribute to the measurement.

The superscript in \eqref{firstreturn} records a single conversion. The returning wave also acts on the incoming one. To quantify what was omitted, let $J_+$ integrate a function along the incoming ray from its first point in the closed quadrant, and let $J_-$ integrate along the outgoing ray from time zero. In this notation $v^{(1)}=-imJ_-u^{(0)}$ throughout the strip. The two exact identities are
\[
u=u^{(0)}-imJ_+v,\qquad v=-imJ_-u.
\]
For $0\le t\le T$ each integral has supremum norm at most $T$ times that of its integrand. Substitution gives
\[
 v-v^{(1)}=-m^2J_-J_+v,\qquad
 \|v-v^{(1)}\|_\infty\le (mT)^3\|u\|_\infty ,
\]
where the norms in this calculation are over the space-time strip. For $mT<1$, the same identities give $\|u\|_\infty\le\|H\|_\infty/(1-m^2T^2)$. This calculation suggests that the outgoing boundary trace gains
one derivative relative to the incoming boundary datum. However,
an estimate of the remainder in the supremum norm alone does not
provide sufficient information about its regularity. To establish
the precise Sobolev regularity of the outgoing component on arbitrary
finite time intervals, we analyze the full linear boundary solution
operator in Section~3.


\subsection{Main results}
\emph{Boundary regularity.}
Let $\mathcal B_mH=(u_1,u_2)^{\mathsf T}$ denote the linear response to incoming data alone. We initially consider smooth causal signals. The Fourier operator extends to all $H^r(\R)$, including noncausal inputs, for which we make no zero-initial-data assertion. For $m>0$, $r\in\R$ and $(d_1,d_2)=(0,1)$, Theorem~\ref{boundarytheorem} gives
\[
\sup_{t\in\R}\|u_j(\cdot,t)\|_{H^{r+d_j}(\R_+)}
+\sup_{x\ge0}\|u_j(x,\cdot)\|_{H^{r+d_j}(\R)}
\le C_{r,m}\|H\|_{H^r(\R)}.
\]
For any $T>0$ neither exponent can be increased, even at one fixed time $0<t_0\le T$ or one fixed position $0\le x_0<T$ with observation on $(0,T)$ and $H\in C_c^\infty(0,T)$ (Proposition~\ref{boundarysharpness}). In particular this gain concerns waves generated by the boundary alone. An initially rough outgoing wave can carry its own irregularities.

A temporal trace here means the entire time record at a fixed position, including positions in the interior. The spatial estimate describes a snapshot taken at a fixed time. These two measurements are quite different. In time the Fourier representation reduces the estimate to multiplication by a scalar function. For a spatial snapshot the same representation superposes propagating and exponentially decaying modes. Both must be estimated up to the frequencies separating these two regimes.

\emph{Recovery from the outgoing trace.}
Let $\mathcal R_{m,T}H=u_2(0,\cdot)|_{(0,T)}$. For $1/2<s<3/2$ and $m>0$, this map is an isomorphism
\[
\{H\in H^s(0,T):H(0)=0\}
\longrightarrow
\{K\in H^{s+1}(0,T):K(0)=K'(0)=0\}.
\]
Corollary~\ref{inverse} gives an explicit inverse and a formulation at all nonnegative orders, including the critical half-integers.

\emph{Nonlinear evolution.}
Let $1/2<s<3/2$, $g\in H^s(\R_+)^2$ and $h\in H^s(0,T)$ for every $T>0$, with $h(0)=g_1(0)$. For all the coefficients in \eqref{N}, Theorems~\ref{localWP} and~\ref{globalWP} give a unique solution
\[
\Psi\in C([0,\infty);H^s(\R_+)^2)\cap C^1([0,\infty);H^{s-1}(\R_+)^2),
\qquad
\sup_{x\ge0}\|\Psi(x,\cdot)\|_{H^s(0,T)^2}<\infty .
\]
Uniqueness holds in the spatial continuity class alone. On every finite interval the map from compatible data to the solution is Lipschitz on bounded sets in the combined spatial and temporal norm.

\emph{Nonlinear measurement.}
The outgoing wave gains one derivative in both spatial snapshots and temporal records exactly when its initial profile $g_2$ belongs to $H^{s+1}(\R_+)$. Indeed, moving an outgoing ray parallel to the incoming direction differentiates $u$ only through its known transport equation. The derivative of $v$ that appears in this calculation satisfies a linear equation along the outgoing ray. This argument avoids differentiating $h$ directly. For $g=0$ and $m>0$ the resulting map $h\mapsto v(0,\cdot)$ is locally invertible near zero between the same two spaces as in Corollary~\ref{inverse}. Its local range includes records of exact order $s+1$ (Theorem~\ref{nonlineartrace}).

The extra regularity of the initial outgoing wave is essential. For free massless transport $v(x,t)=g_2(x+t)$, so the detector simply reads a restriction of $g_2$. An arbitrary initial profile need not gain any regularity in transit.

\subsection{Relation to earlier work}
For the Cauchy problem, Delgado \cite{delgado} used estimates along characteristics. Pelinovsky \cite{pel} surveys the one-dimensional theory. Huh \cite{huh} proved global existence for the Gross--Neveu equation. The whole-line Sobolev theory for Thirring and Gross--Neveu interactions already includes the class $C_tH^s_x\cap C_t^1H^{s-1}_x$ for $s>1/2$ \cite{huh,zzline}. Selberg \cite{sel} uses integrating factors to control the interaction along characteristics.

The Cauchy theory also reaches much rougher data. See Selberg and Tesfahun \cite{selberg-tesfahun} for low-regularity results, Candy \cite{candy2011} for the critical Thirring problem, and refrences \cite{hm,zzline} for Gross--Neveu equations. In particular Zhang and Zhao obtained unique global strong solutions for $L^2$ data in their approximation class. Selberg \cite{sel} gave a simplified critical-space argument covering both models. These results concern specific interactions. Here the lower bound $s>1/2$ allows pointwise corner compatibility and a common algebra estimate for all of \eqref{N}.

Naumkin \cite{naumkin} proved local existence and small-data global existence for the inhomogeneous Thirring problem and studied the asymptotic behavior of small solutions. In \cite{liu}, authors studied low-regularity Thirring solutions by a restricted-norm method and also reported global existence. Our comparison concerns the estimates for an independently prescribed incoming signal. We make no claim to improve the low-regularity threshold in that work.

Zhang and Zhao \cite{zhang-zhao} proved global results including an $L^2$ strong-solution theory for Gross--Neveu type systems on a moving domain. Their dissipative boundary law relates the incoming component to the outgoing one. The characteristic flux method has a direct precedent there. With a freely prescribed $h$, the cumulative incoming charge $\int_0^T|h|^2$ enters our bound on each characteristic. We use that bound first to control amplitudes and then to propagate both spatial and temporal Sobolev norms. Specifically, a transport estimate at order $\rho=\max(0,s-1)$ bounds the time traces needed for the forced equation without assuming an a priori bound at order $s$.

For the linear Dirac half-line problem, authors in \cite{bbc} derived and justified integral formulas using the unified transform and studied boundary behavior, compatibility, uniqueness and asymptotics. Here we isolate the multiplier from incoming to outgoing data. The temporal gain on the whole line follows immediately from its magnitude and Plancherel's theorem. The additional issues are to prove sharpness after restriction in space and time and to show that the inverse respects the observation interval. The separation of the initial, interior and boundary contributions is related to the boundary integral approach for dispersive equations \cite{bsz2002,bsz2018}. For this first-order system the distinction between the two propagation directions determines the gain.

\subsection{Plan of the proof}
Section~\ref{part2} constructs the linear operators. Section~\ref{part3} proves the sharp estimates and the inverse formula. Section~\ref{part4} isolates the endpoint contribution in the retarded integral and proves both short-time and integrated estimates. Section~\ref{part5} gives the contraction and uniqueness arguments. Section~\ref{part6} controls the charge and amplitudes. In Section~\ref{part7} a transport estimate below order $1/2$ supplies the missing temporal bound for the global argument. Corollary~\ref{growth} makes the time dependence explicit. Proposition~\ref{polygrowth} treats the massless phase interactions. Section~\ref{sec:nonlinear-recovery} establishes the nonlinear gain and local recovery, then discusses boundary feedback.

\section{Preliminaries and linear solution operators}\label{part2}
\subsection{Notation and preliminary estimates}\label{sec:prelim}
We use the same Sobolev scale for the spatial profile on a half-line and the time record on a finite interval. We specify the norms since several arguments compare intervals whose length tends to zero.
The Fourier transform on the line is
\[
\widehat U(\xi)=\int_\R e^{-i\xi x}U(x)\dd x.
\]
The same convention is used in the time variable, with dual variable $\tau$.
The spectral function is
\begin{equation}
\omega(\xi)=\sqrt{\xi^2+m^2},
\end{equation}
where the nonnegative square root is used for real frequencies.
We use the Fourier-based norm
$\|U\|_{H^r(\R)}^2=(2\pi)^{-1}\int_\R\langle\xi\rangle^{2r}
|\widehat U(\xi)|^2\dd\xi$ and its restriction norm on intervals and half-lines. In particular,
restriction to a smaller interval is contractive. We use the usual Hilbert
product norms for spinors.
For fractional exponents in $(0,1)$ we also use the equivalent norm
consisting of the $L^2$ norm and the Gagliardo seminorm.

Here and below $\langle\xi\rangle=(1+|\xi|^2)^{1/2}$. For an interval $I$, our convention is
\[
 \|f\|_{H^r(I)}=\inf\{\|F\|_{H^r(\R)}: F|_I=f\}.
\]
For example, when $s>1/2$ the constant function $1$ on $(0,T)$ has restriction norm bounded below independently of $T$ by the whole-line point evaluation inequality. Its $L^2$ norm, however, tends to zero. In estimating the nonlinear problem we shall identify explicitly the terms that become small with $T$. Equivalence of two norms for each fixed interval would not by itself give the uniform estimates we need.

Fix $\chi\in C_c^\infty(\R)$ equal to one on $[-1,1]$.
We give the truncation argument since its constants will also be needed on arbitrarily short intervals.

\begin{lemma}[Truncation]\label{truncation}
Multiplication by $\mathbf1_{(0,\infty)}$ is bounded on $H^\rho(\R)$ for $0\le\rho<1/2$. For $1/2<s<3/2$ it is bounded on the subspace of $H^s(\R)$ with trace zero at the origin.
\end{lemma}
\begin{proof}
For $0<r<1$, $r\ne1/2$, write $I=\|t^{-r}v(t)\|_{L^2(0,\infty)}$. Start with smooth compactly supported $v$, requiring $v(0)=0$ when $r>1/2$. The reverse triangle inequality gives
\[
 |1-\lambda^{r-1/2}| I\le
 \|t^{-r}(v(t)-v(\lambda t))\|_{L^2(0,\infty)} .
\]
Square and integrate over $2<\lambda<3$. The left side gives a positive multiple of $I^2$. On the right substitute $y=\lambda t$ and use $t\le y-t\le2t$ to bound the integral by a constant times the squared Gagliardo seminorm. More precisely, since $\int_2^3|1-\lambda^{r-1/2}|^2\dd\lambda>0$, this gives
\begin{equation}\label{hardy}
\int_0^\infty\frac{|v(t)|^2}{t^{2r}}\dd t
\le C_r\int_0^\infty\!\int_0^\infty
\frac{|v(t)-v(y)|^2}{|t-y|^{1+2r}}\dd y\dd t .
\end{equation}
For $r>1/2$ the zero trace is essential for finiteness on the left. The cross term in the seminorm of the zero extension is $I^2/r$. Density proves both claims below order one (for $r>1/2$ subtract the trace of each approximant times a fixed smooth cutoff). The $L^2$ case is immediate. For $1\le s<3/2$ the weak derivative of the truncation is $\mathbf1_{(0,\infty)}v'$ because the trace vanishes. Apply the first assertion at $s-1$.
\end{proof}
Translation gives the same constants at every endpoint. In particular, for $\rho<1/2$, $\rho\ge0$, multiplication by any interval indicator is uniformly bounded by composition. Taking the infimum over extensions proves the corresponding zero-extension bound from any interval.

\subsection{The initial and interior terms}
The linear problem associated with \eqref{nonlinear} is
\begin{equation}\label{linear}
D_+\psi_1=-im\psi_2+f_1,\quad D_-\psi_2=-im\psi_1+f_2,\quad
\Psi(x,0)=g(x),\quad \psi_1(0,t)=h(t).
\end{equation}
For whole-line extensions $G,F$ of $g,f$ in space, put
\[
\Phi(t)=\mathcal U_m(t)G,\qquad W(t)=\int_0^t \mathcal U_m(t-r)F(r)\dd r.
\]
The Fourier symbol of $\mathcal U_m(t)$ is
\[
e^{t\mathsf M(\xi)}=\cos(t\omega)I+\frac{\sin(t\omega)}{\omega}\mathsf M(\xi),
\qquad \mathsf M(\xi)=\begin{pmatrix}-i\xi&-im\\-im&i\xi\end{pmatrix}.
\]
Indeed $\mathsf M^2=-\omega^2I$, and the quotient equals $t$ by continuity at $\omega=0$. On restricting $\Phi+W$ to $x>0$, the remaining incoming datum is
$H=h-\phi_1(0,\cdot)-w_1(0,\cdot)$, where $\Phi=(\phi_1,\phi_2)^{\mathsf T}$ and $W=(w_1,w_2)^{\mathsf T}$. Section~\ref{part4} constructs a causal extension of this difference.

It is useful to write out how initial data and interior forcing enter separately. For $G=(G_1,G_2)^{\mathsf T}$ the first component of the unforced evolution has transform
\[
 \widehat\phi_1(\xi,t)=
 \left(\cos(t\omega)-i\xi\frac{\sin(t\omega)}{\omega}\right)\widehat G_1(\xi)
 -im\frac{\sin(t\omega)}{\omega}\widehat G_2(\xi).
\]
For $\phi_2$ exchange $G_1$ and $G_2$ and change the sign of the term containing $i\xi$. An impulse $F(r)\dd r$ applied at time $r$ contributes the same expression with $G$ replaced by $F(r)\dd r$ and $t$ by $t-r$. Only $r<t$ contributes. In particular the trace of the first component of the forced evolution is not prescribed by $h$. We must subtract that trace as well as the initial evolution's trace before applying the boundary operator.
\subsection{The boundary term}
For $m>0$ we first construct a candidate response to a smooth signal supported in positive time. With Laplace parameter $\Re z>0$ the spatial system has matrix
\[
\begin{pmatrix}-z&-im\\ im&z\end{pmatrix},\qquad
\kappa(z)=\sqrt{z^2+m^2},\quad \Re\kappa(z)>0 .
\]
To see how the spatial mode is selected, denote the transformed components by $U_1,U_2$. With zero initial data they satisfy
\[
 (z+\partial_x)U_1=-imU_2,\qquad (z-\partial_x)U_2=-imU_1 .
\]
Eliminating $U_2$ gives $\partial_x^2U_1=(z^2+m^2)U_1$. The number $z^2+m^2$ avoids the nonpositive real axis for $\Re z>0$, so the square root above is analytic there. The growing exponential cannot occur in a spatially square-integrable solution. The remaining mode has
\[
 U_1(x,z)=e^{-x\kappa(z)}U_1(0,z),\qquad
 \frac{\kappa(z)-z}{im}=-\frac{im}{z+\kappa(z)}=:\Theta(z),\qquad
 U_2=\Theta(z)U_1 .
\]
These identities motivate the candidate operator. We verify its bounds and causality below independently of this calculation. As $z=\epsilon+i\tau$ approaches the imaginary axis, the sign of $2\epsilon\tau$ determines the side from which the square root approaches its cut. Thus the boundary symbols are
\[
\kappa_m(\tau)=
\begin{cases}
\sqrt{m^2-\tau^2},&|\tau|\le m,\\
i\,\mathrm{sgn}(\tau)\sqrt{\tau^2-m^2},&|\tau|>m,
\end{cases}
\qquad
\Theta_m(\tau)=-\frac{im}{i\tau+\kappa_m(\tau)} .
\]
For any Schwartz function $H$ on the time line we thus define
\begin{align}
u_1(x,t)&=\frac1{2\pi}\int_\R e^{i\tau t}e^{-\kappa_m(\tau)x}\widehat H(\tau)\dd\tau,\label{uone}\\
u_2(x,t)&=\frac1{2\pi}\int_\R e^{i\tau t}e^{-\kappa_m(\tau)x}\Theta_m(\tau)\widehat H(\tau)\dd\tau.\label{utwo}
\end{align}

\begin{figure}[htbp]
\centering
\begin{tikzpicture}[x=2.05cm,y=2.65cm,font=\small,>=Latex]
\fill[incoming!7] (0,0) rectangle (1,1.12);
\draw[->] (0,0)--(5.35,0) node[right] {$|\tau|/m$};
\draw[->] (0,0)--(0,1.24) node[left] {$|\Theta_m|$};
\foreach \x in {1,2,3,4,5}{\draw (\x,0)--(\x,-.022) node[below] {$\x$};}
\foreach \y in {0.5,1}{\draw (0,\y)--(-.03,\y) node[left] {$\y$};}
\draw[dotted] (1,0)--(1,1.12);
\draw[incoming,thick] (0,1)--(1,1);
\draw[incoming,thick,samples=120,domain=0:2.29243,variable=\q] plot ({(exp(\q)+exp(-\q))/2},{exp(-\q)});
\draw[outgoing,dashed,thick,samples=80,domain=1:5] plot (\x,{.5/\x});
\node[align=center] at (.5,.5) {stop\\band};
\node[incoming] at (2.8,.82) {reflection amplitude};
\draw[incoming,->] (2.25,.74)--(1.43,.42);
\node[outgoing] at (3.95,.52) {$m/(2|\tau|)$};
\draw[outgoing,->] (3.95,.43)--(3.95,.13);
\end{tikzpicture}
\caption{The solid curve is the exact amplitude ratio. The dashed curve shows its high-frequency approximation. Squaring the solid curve gives the ratio of the reflected and incident intensities.}\label{fig:reflection}
\end{figure}
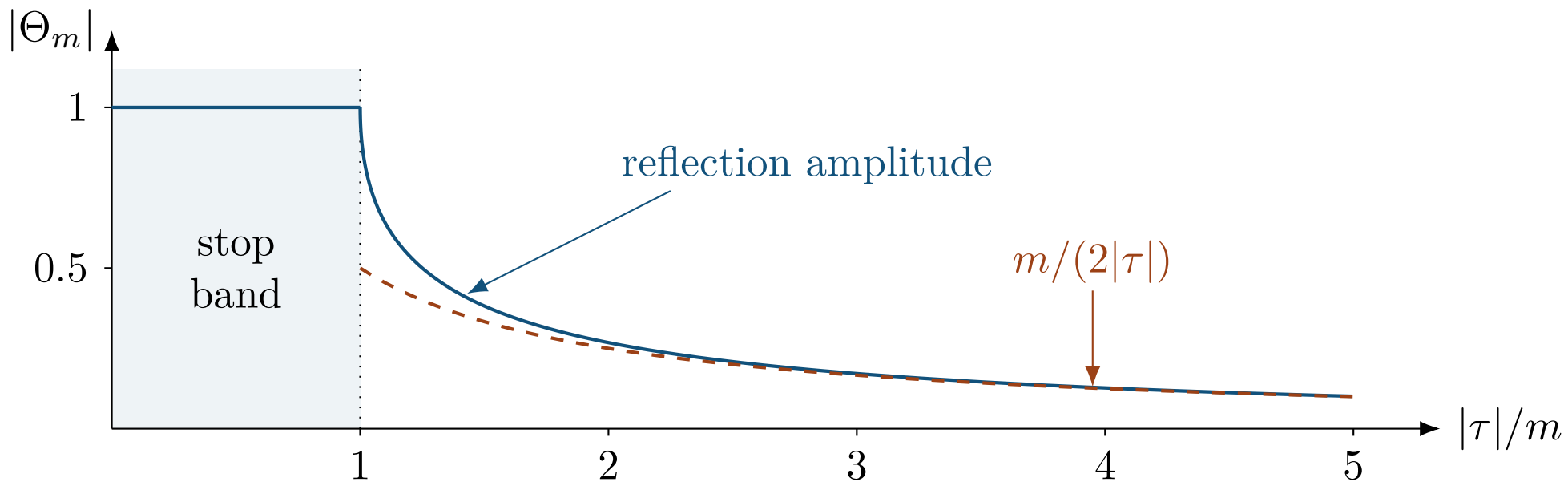

We write $\mathcal B_mH=(u_1,u_2)^{\mathsf T}$. Substitution in the transformed equations verifies the homogeneous system and $u_1(0,\cdot)=H$. The support and initial value assertions follow in Section~\ref{part3}. When $m=0$ set $\mathcal B_0H=(H(t-x),0)^{\mathsf T}$.
For $m>0$,
\[
|\Theta_m(\tau)|=
\begin{cases}1,&|\tau|\le m,\\
m/(|\tau|+\sqrt{\tau^2-m^2}),&|\tau|>m.
\end{cases}
\]
For $|\tau|<m$ the temporal mode is evanescent, with decay length $(m^2-\tau^2)^{-1/2}$. Its two components have equal modulus and the current $|u_1|^2-|u_2|^2$ vanishes. For $|\tau|>m$ the spatial factor oscillates and the current for unit incident amplitude is $1-|\Theta_m(\tau)|^2>0$. The transition is shown in Figure~\ref{fig:reflection}. These assertions concern a single frequency. The transient flux for a pulse is governed by the balance law in Section~\ref{part6}.

\section{Sharp boundary regularity and recovery}\label{part3}
\subsection{Componentwise Sobolev estimates for the boundary operator}
It is worth distinguishing two uses of the frequency variable. The real number $\tau$ is a temporal frequency. In the propagating region the corresponding spatial wave number has magnitude $\sqrt{\tau^2-m^2}$. As $|\tau|$ approaches $m$, that wave number tends to zero even though the temporal frequency stays away from zero. We therefore begin with time traces, for which there is no change of frequency variable.
For fixed $m>0$, let $\mathcal R_m$ denote the temporal Fourier multiplier
with symbol $\Theta_m$. The exact magnitude formula in the preceding
section implies
\begin{equation}\label{thetaelliptic}
\delta_m\ang{\tau}^{-1}\le |\Theta_m(\tau)|\le C_m\ang{\tau}^{-1},
\qquad \tau\in\R,
\end{equation}
where $0<\delta_m\le C_m<\infty$. In particular,
$\mathcal R_m:H^r(\R)\to H^{r+1}(\R)$ is a bounded isomorphism for every
$r\in\R$, with inverse multiplier $\Theta_m^{-1}$. Define the scalar
propagation operator
\[
(\mathcal P_m K)(x,t)=\frac1{2\pi}\int_\R e^{i\tau t-x\kappa_m(\tau)}
\widehat K(\tau)\dd\tau.
\]
The two components of the boundary operator factor as
\begin{equation}\label{boundaryfactor}
u_1=\mathcal P_m H,\qquad u_2=\mathcal P_m\mathcal R_m H.
\end{equation}
The formulas are initially understood for Schwartz data and then extended
by the estimates below. We use restriction Sobolev spaces on the half-line
also for negative indices.

\begin{proposition}[Temporal trace estimates]\label{temporal}
Let $m>0$, $s\in\R$, and $H\in H^s(\R)$. Then
\begin{align*}
e^{-mx}\norm{H}_{H^s(\R)}&\le\norm{u_1(x,\cdot)}_{H^s(\R)}\le\norm{H}_{H^s(\R)},\\
\delta_m e^{-mx}\norm{H}_{H^s(\R)}&\le\norm{u_2(x,\cdot)}_{H^{s+1}(\R)}
\le C_m\norm{H}_{H^s(\R)},\qquad x\ge0.
\end{align*}
In particular, $H\mapsto u_2(0,\cdot)=\mathcal R_m H$ is an isomorphism
from $H^s(\R)$ onto $H^{s+1}(\R)$.
\end{proposition}
\begin{proof}
Since $0\le\Re\kappa_m(\tau)\le m$, the modulus of the propagation
multiplier lies between $e^{-mx}$ and $1$. The assertions follow by
Plancherel, \eqref{thetaelliptic}, and \eqref{boundaryfactor}.
\end{proof}

\subsection{Spatial estimates -- hyperbolic and evanescent modes}
The temporal estimate allows the spatial point to be fixed before taking a norm. Interchanging the roles of $x$ and $t$ now leaves a different problem. When $|\tau|>m$ the integrand is a plane wave in $x$. When $|\tau|<m$ the exponential is real and extending it to $x<0$ would cause growth. In the latter case an estimate directly on the physical half-line avoids any such extension.
\begin{lemma}\label{scalarpropagation}
Let $m>0$ and $r\in\R$. Then
\begin{equation}\label{scalarpropagationest}
\sup_{t\in\R}\norm{(\mathcal P_m K)(\cdot,t)}_{H^r(\R_+)}
\le C_{r,m}\norm{K}_{H^r(\R)}.
\end{equation}
Moreover, the part $\mathcal P_{m,\mathrm{ev}}$ corresponding to $|\tau|<m$
satisfies, for every $q,r\in\R$,
\begin{equation}\label{evsmooth}
\sup_t\norm{(\mathcal P_{m,\mathrm{ev}}K)(\cdot,t)}_{H^q(\R_+)}+
\sup_{x\ge0}\norm{(\mathcal P_{m,\mathrm{ev}}K)(x,\cdot)}_{H^q(\R)}
\le C_{q,r,m}\norm{K}_{H^r(\R)}.
\end{equation}
\end{lemma}
\begin{proof}
For positive hyperbolic frequencies, set $\sigma=\sqrt{\tau^2-m^2}$.
Then $\tau=\sqrt{\sigma^2+m^2}$ and $\dd\tau=(\sigma/\tau)\dd\sigma$.
The resulting oscillatory integral extends to all $x\in\R$ as
\[
V_+(x,t)=\frac1{2\pi}\int_0^\infty e^{-i\sigma x}
 e^{it\sqrt{\sigma^2+m^2}}\widehat K(\sqrt{\sigma^2+m^2})
 \frac{\sigma}{\sqrt{\sigma^2+m^2}}\dd\sigma.
\]
Plancherel and a change back to $\tau$ give
\begin{equation}\label{hypone}
\norm{V_+(\cdot,t)}_{H^r(\R)}^2=
\frac1{2\pi}\int_m^\infty
\ang{\sqrt{\tau^2-m^2}}^{2r}
\frac{\sqrt{\tau^2-m^2}}{\tau}|\widehat K(\tau)|^2\dd\tau.
\end{equation}
Since $1+\tau^2=1+\sigma^2+m^2$, the weights $\ang{\sigma}$ and
$\ang{\tau}$ are equivalent with constants depending only on $m$.
This is valid for arbitrary real powers, including negative powers.
The Jacobian factor is at most one. The negative hyperbolic frequencies
are handled by $\tau=-\sqrt{\sigma^2+m^2}$, giving the same bound.
Restriction of these extensions yields the hyperbolic estimate.

For the evanescent part, put $\alpha_m(\tau)=\sqrt{m^2-\tau^2}$ and
\[
\mathcal L_m Q(x)=\int_{-m}^m e^{-x\alpha_m(\tau)}Q(\tau)\dd\tau.
\]
This operator is Hilbert--Schmidt from $L^2(-m,m)$ to $L^2(\R_+)$, since
\[
\norm{\mathcal L_m}_{\mathrm{HS}}^2
=\frac12\int_{-m}^m\frac{\dd\tau}{\sqrt{m^2-\tau^2}}=\frac\pi2.
\]
For every nonnegative integer $k$,
$\partial_x^k\mathcal L_m Q=\mathcal L_m[(-\alpha_m)^kQ]$, and hence
\[
\norm{\partial_x^k\mathcal L_m Q}_{L^2(\R_+)}
\le (\pi/2)^{1/2}m^k\norm{Q}_{L^2(-m,m)}.
\]
Taking $Q=e^{it\tau}\widehat K(\tau)$, the compact frequency interval
implies $\norm{Q}_{L^2(-m,m)}\le C_{r,m}\norm{K}_{H^r(\R)}$ for every
$r\in\R$. Integer Sobolev estimates and restriction-space embeddings give
the spatial estimate in \eqref{evsmooth} for every $q\in\R$. The temporal
estimate in \eqref{evsmooth} follows directly by Plancherel, since all
frequencies lie in $[-m,m]$ and the propagation multiplier has modulus
at most one. Together with the hyperbolic estimate this proves
\eqref{scalarpropagationest}.
\end{proof}

\begin{theorem}[Boundary regularity]\label{boundarytheorem}
Let $m>0$, $s\in\R$, and $H\in H^s(\R)$. Define $u_j$ by the
continuous extension of the Fourier representations. In particular,
for general $s$ the temporal traces are understood as distributions
defined by those representations. Then
\[
u_1\in C(\R;H^s(\R_+)),\qquad u_2\in C(\R;H^{s+1}(\R_+)),
\]
and
\begin{align}\label{sharpboundaryest}
&\sup_t\norm{u_1(\cdot,t)}_{H^s(\R_+)}
+\sup_{x\ge0}\norm{u_1(x,\cdot)}_{H^s(\R)}\notag\\
&\quad+\sup_t\norm{u_2(\cdot,t)}_{H^{s+1}(\R_+)}
+\sup_{x\ge0}\norm{u_2(x,\cdot)}_{H^{s+1}(\R)}
\le C_{s,m}\norm{H}_{H^s(\R)}.
\end{align}
For $m=0$, $\mathcal B_0 H=(H(t-x),0)^{\mathsf T}$ and the incoming
estimates hold for every $s\in\R$, while the outgoing component vanishes.
\end{theorem}
\begin{proof}
Use Proposition~\ref{temporal} for the temporal bounds and
Lemma~\ref{scalarpropagation} with $K=H$, $r=s$, and with
$K=\mathcal R_m H$, $r=s+1$, for the spatial bounds. For Schwartz data
these formulas agree with the original representations. Continuity in
time follows from the uniform spatial estimates and the strong continuity
of translations of $H$ in $H^s(\R)$; density gives the same conclusions
for all data. For $m=0$ use the translation formula and restriction. The multiplier
formulas satisfy the Dirac equations in distributions on the open
half-plane, by approximation from Schwartz data and continuity of
distributional differentiation.
\end{proof}

\subsection{Causality and compatibility}
\begin{lemma}[Causality]\label{causal}
For $H\in L^2(\R)$ supported in $[0,\infty)$ and each $x\ge0$, the time trace satisfies
\[
\supp(\mathcal B_m H)(x,\cdot)\subseteq[x,\infty).
\]
If also $H\in H^s(\R)$ with $s>1/2$, the vanishing for $t<x$ holds pointwise and both initial components are zero.
\end{lemma}
\begin{proof}
The assertion for $m=0$ follows from the translation formula. Let $m>0$.
For $\Re z>0$ define $\kappa(z)=\sqrt{z^2+m^2}$ with positive real part,
and $\Theta(z)=-im/(z+\kappa(z))$. These are analytic in the right
half-plane. Writing $z=a+ib$, $a>0$, we have
\[
(\Re\kappa(z))^2=\tfrac12\left(\sqrt{(a^2-b^2+m^2)^2+4a^2b^2}
+a^2-b^2+m^2\right)\ge a^2,
\]
since the expression is nondecreasing in $m^2$ and equals $a^2$ at $m=0$.
If $w=z+\kappa(z)$, then $z=(w-m^2/w)/2$, so
$\Re z=\tfrac12\Re w(1-m^2/|w|^2)>0$. As $\Re w>0$, we have
$|w|>m$, and hence $|\Theta(z)|\le1$.
Consequently both $e^{-x(\kappa(z)-z)}$ and
$e^{-x(\kappa(z)-z)}\Theta(z)$ are bounded analytic functions in the
right half-plane. The Laplace transform of the causal $L^2$ function $H$
belongs to the Hardy space $\mathcal H^2$ of that half-plane. Multiplication by
either of these bounded analytic functions preserves $\mathcal H^2$. By the
Paley--Wiener theorem for the Laplace transform \cite{pw}, the corresponding
inverse transforms are supported in $[0,\infty)$. The additional factor
$e^{-xz}$ translates that support to $[x,\infty)$. Their Fourier boundary
values are exactly the multipliers in \eqref{uone}--\eqref{utwo} applied
to $\widehat H$, so the desired support property follows. If $H\in H^s$ with $s>1/2$, the $H^s$
temporal traces are continuous, and the spatial continuity from
Theorem~\ref{boundarytheorem} gives the stated zero initial condition.
\end{proof}

\begin{remark}
When $1/2<s<3/2$, any $H\in H^s(0,T)$ with $H(0)=0$ admits a causal
extension with norm bounded by $C_s\norm{H}_{H^s(0,T)}$: take a full-line
extension with norm at most twice the restriction norm and apply
Lemma~\ref{truncation}. If $T\le1$, the extension may also be multiplied
by $\chi$. The infimum must be taken over causal extensions, or estimated
by this construction; an arbitrary extension need not yield zero initial
data. At $s=3/2$ and above, a different compatibility analysis is needed.
\end{remark}

\subsection{Recovery on a finite time interval}
For $r\ge0$ define $\mathcal H_+^r(0,T)$ as the restrictions to $(0,T)$ of $H^r(\R)$ functions supported in $[0,\infty)$, with the infimum of their whole-line norms. There is no constraint at $T$.

\begin{remark}[One-sided Lions--Magenes spaces]\label{LM}
At $r=k+1/2$, $k$ a nonnegative integer, membership in $\mathcal H_+^r(0,T)$ is equivalent to $H\in H^r(0,T)$ with vanishing traces of all orders $j<k$ at zero and
\[
 I_k(H)=\int_0^T |H^{(k)}(t)|^2\frac{\dd t}{t}<\infty .
\]
More precisely, for $\mu_k=\|H\|_{H^r(0,T)}^2$,
\[
 \mu_k+I_k(H)\le C_k\|H\|_{\mathcal H_+^r}^2
 \le C_k'\big((1+T^{-1})\mu_k+I_k(H)\big).
\]
Indeed, the lower traces of any causal extension vanish by continuity. The cross term of the whole-line $H^{1/2}$ seminorm of its $k$th derivative is twice the corresponding weighted integral over positive times. This proves necessity and the first bound. Conversely take an extension $H_e$ of norm at most $2\sqrt{\mu_k}$ and truncate at zero. The lower trace conditions eliminate all point masses when differentiating $k$ times. The cross term is now $2I_k(H)$ plus a tail at most $2T^{-1}\|H_e^{(k)}\|_2^2$. The positive-time seminorm and all lower norms are controlled by the extension, giving the second estimate. The quotient norm used in the next result avoids the horizon dependence in this comparison.
\end{remark}
\begin{corollary}[Finite-interval inverse]\label{inverse}
For $T>0$, $m>0$ and $r\ge0$, the outgoing trace induces an isomorphism
\[
\mathcal R_{m,T}:\mathcal H_+^r(0,T)\longrightarrow\mathcal H_+^{r+1}(0,T),
\qquad
\mathcal R_{m,T}^{-1}K=\frac{2i}{m}K'-\mathcal R_{m,T}K .
\]
The operator norms in both directions are bounded independently of $T$ in these quotient norms. For $1/2<s<3/2$ the domain at $r=s$ consists of $H^s(0,T)$ functions with $H(0)=0$, and the range consists of $H^{s+1}(0,T)$ functions with $K(0)=K'(0)=0$, with equivalent restriction norms.
\end{corollary}
\begin{proof}
The identity $(\kappa(z)-z)(\kappa(z)+z)=m^2$ gives
$\Theta(z)^{-1}=2iz/m-\Theta(z)$. Its boundary values give the stated inverse on the line. Lemma~\ref{causal} applies at $x=0$ already for $L^2$ data. Hence $\mathcal R_m$ preserves causal support for every $r\ge0$. Differentiation preserves support as well, so the inverse has the same property. Two causal extensions agreeing on $(0,T)$ differ by a function supported in $[T,\infty)$. Translation invariance shows that both operators preserve this latter support. They therefore descend to the quotient spaces, where the compositions are identities and the bounds follow by taking infima. In the inverse formula $\mathcal R_{m,T}$ acts on $K$ via the natural inclusion into the domain.

For the stated trace characterizations necessity follows from continuity of the whole-line representatives and, for $K$, of the first derivative. For sufficiency, truncate an arbitrary extension of $H$ by Lemma~\ref{truncation}. For an extension $V$ of $K$, the derivative of $\mathbf1_{(0,\infty)}V$ is $\mathbf1_{(0,\infty)}V'$ since $V(0)=0$. Apply Lemma~\ref{truncation} to $V'$ using $V'(0)=0$, and use the $L^2$ bound for $V$ itself. Taking infima proves norm equivalence.
\end{proof}

\subsection{Sharpness for smooth causal boundary data}
The inverse just proved recovers a boundary record. It does not imply a lower bound for the norm of a snapshot on the half-line. A spatial extension with large norm might have most of that norm in $x<0$. To exclude this possibility we send in a rapidly oscillating pulse of fixed envelope and test the resulting field against a second oscillation supported strictly inside the observed region.
The full-line temporal lower bounds in Proposition~\ref{temporal} already
imply optimality of the temporal orders on the whole line. The following
result shows that neither restriction to a finite time interval nor
restriction to the physical spatial half-line improves any of the orders.

\begin{proposition}[Finite-horizon sharpness]\label{boundarysharpness}
Fix $m>0$, $s\in\R$, $T>0$, and $\varepsilon>0$. Write $d_1=0$ and
$d_2=1$. For each $j=1,2$ the following assertions hold.

\noindent (i) At any fixed $t_0\in(0,T]$, there is no constant $C$ such that
\[
\norm{u_j(\cdot,t_0)}_{H^{s+d_j+\varepsilon}(\R_+)}
\le C\norm{H}_{H^s(\R)}
\]
for all $H\in C_c^\infty(0,T)$.

\noindent (ii) At any fixed $x_0\in[0,T)$, there is no constant $C$ such that
\[
\norm{u_j(x_0,\cdot)}_{H^{s+d_j+\varepsilon}(0,T)}
\le C\norm{H}_{H^s(\R)}
\]
for all $H\in C_c^\infty(0,T)$.

For $m=0$ the incoming assertions remain valid and the outgoing
component is identically zero.
\end{proposition}
\begin{proof}
Let $\theta\in C_c^\infty(0,T)$ be nonzero, to be chosen below, and set
\[
H_N(t)=N^{-s}e^{iNt}\theta(t),\qquad N\to\infty.
\]
For every real $s$, $\norm{H_N}_{H^s(\R)}\to\norm{\theta}_{L^2(\R)}$.
Indeed, $\widehat H_N(\tau)=N^{-s}\widehat\theta(\tau-N)$, and the normalized
Sobolev weight tends to one pointwise and is bounded by a fixed polynomial
in $\tau-N$ (by Peetre's inequality). These data are smooth and causal,
and satisfy every zero-initial-data corner compatibility condition.
Let $u_{j,N}$ be the corresponding pure boundary solutions. Define
$M_1(\tau)=1$, $M_2(\tau)=\Theta_m(\tau)$, and $\gamma_1=1$, $\gamma_2=-m/2$.
We claim that, uniformly on compact subsets of $x\ge0$, $t\in\R$,
\begin{equation}\label{packetasymptotic}
N^{s+d_j}e^{-iN(t-x)}u_{j,N}(x,t)\longrightarrow \gamma_j\theta(t-x).
\end{equation}
In fact, changing $\tau=N+\nu$ in the representation, the expression
on the left becomes
\begin{equation}\label{packetintegral}
\frac1{2\pi}\int_\R e^{i\nu(t-x)}
 e^{-x[\kappa_m(N+\nu)-i(N+\nu)]}
 N^{d_j}M_j(N+\nu)\widehat\theta(\nu)\dd\nu.
\end{equation}
For fixed $\nu$, as $N\to\infty$, we have
$\kappa_m(N+\nu)-i(N+\nu)\to0$ and
$N\Theta_m(N+\nu)\to-m/2$. The exponential has modulus at most one and
converges uniformly for bounded $x$. On $|\nu|\le N/2$, the factor
$N^{d_j}|M_j(N+\nu)|$ is uniformly bounded for sufficiently large $N$.
On $|\nu|>N/2$ it is bounded by $C(1+|\nu|)$ since $|M_j|\le1$.
The rapid decay of $\widehat\theta$ provides an integrable majorant,
so dominated convergence proves \eqref{packetasymptotic} (uniformly in
$t$ and on bounded sets of $x$).

For (i), choose a nonzero real $\theta$ supported in $(0,t_0)$, and set
$\varphi(x)=\theta(t_0-x)$ on $\R$. Then $\varphi\in C_c^\infty(\R_+)$.
Writing $r=s+d_j+\varepsilon$, \eqref{packetasymptotic} gives
\[
N^{s+d_j}\left|\int_0^\infty u_{j,N}(x,t_0)
 e^{iNx}\varphi(x)\dd x\right|
\longrightarrow |\gamma_j|\norm{\varphi}_{L^2}^2>0.
\]
On the other hand, the pairing against the compactly supported test
function is bounded by the restriction $H^r(\R_+)$ norm times
$\norm{e^{-iN\cdot}\varphi}_{H^{-r}(\R)}$. The latter norm is at most
$C_{r,\varphi}N^{-r}$, by the same modulation argument as for $H_N$.
Thus for some $C_*>0$ and all large $N$,
\begin{equation}\label{spatialsharp}
\norm{u_{j,N}(\cdot,t_0)}_{H^{s+d_j+\varepsilon}(\R_+)}
\ge C_* N^{\varepsilon}.
\end{equation}
This pairing argument is essential: a lower bound on a particular
full-line spatial extension alone would not give a lower bound on the
restriction norm.

For (ii), choose a nonzero real $\theta$ supported in $(0,T-x_0)$.
Put $\varphi(t)=\theta(t-x_0)$, which belongs to $C_c^\infty(0,T)$.
Use \eqref{packetasymptotic} at $x=x_0$ and integrate against
$e^{-iNt}\varphi(t)$. The identical restriction-space duality argument
now yields
\begin{equation}\label{temporalsharp}
\norm{u_{j,N}(x_0,\cdot)}_{H^{s+d_j+\varepsilon}(0,T)}
\ge C_* N^{\varepsilon}.
\end{equation}
Since the input norms remain bounded, both assertions follow. The massless
incoming case follows from the exact translation formula, and the
outgoing case is trivial.
\end{proof}

\begin{remark}
The gain is a property of the pure boundary solution, not of an arbitrary
solution with nonzero initial data or interior forcing. For general
$s\in\R$ the boundary operator is interpreted by continuous extension of
the Fourier formulas. The zero-initial-data interpretation requires
causality and, for classical corner traces, the appropriate compatibility
conditions. The sharpness examples satisfy these conditions automatically.
\end{remark}

\section{Forced evolution and the linear boundary problem}\label{part4}
\subsection{Whole-line estimates}
\begin{lemma}[Homogeneous whole-line estimates]\label{homogeneous}
Let $s>1/2$ and $G\in H^s(\R)^2$. Then
\begin{equation}\label{homspatial}
\norm{\mathcal U_m(t)G}_{H_x^s(\R)^2}=\norm{G}_{H^s(\R)^2},\qquad t\in\R,
\end{equation}
and, for every fixed $\zeta_0\in C_c^\infty(\R)$,
\begin{equation}\label{homtrace}
\sup_{x\in\R}\norm{\zeta_0(t)(\mathcal U_m(t)G)(x)}_{H_t^s(\R)^2}
\le C_{s,m,\zeta_0}\norm{G}_{H_x^s(\R)^2}.
\end{equation}
In particular the temporal trace estimate on $(0,T)$ is uniform for $0<T\le1$.
\end{lemma}
\begin{proof}
Since $\mathsf M(\xi)^*=-\mathsf M(\xi)$ for real $\xi$, the matrix exponential
is unitary. Plancherel proves \eqref{homspatial}, and dominated convergence
shows strong continuity in time. For the temporal estimate use
\[
e^{t\mathsf M(\xi)}=e^{i\omega(\xi)t}\Pi_+(\xi)+e^{-i\omega(\xi)t}\Pi_-(\xi),
\qquad \Pi_\pm(\xi)=\tfrac12\left(I\pm\frac{\mathsf M(\xi)}{i\omega(\xi)}\right).
\]
The projections are uniformly bounded (the value at the single point
$\xi=0$ when $m=0$ is immaterial). It suffices to estimate integrals of
the form
\[
v(x,t)=\int_\R e^{i\xi x}e^{i\omega(\xi)t}a(\xi)\dd\xi;
\]
the negative time phase is treated identically. Take a smooth cutoff $\chi_0$
which equals one for $|\xi|\le1$ and vanishes for $|\xi|\ge2$, and
put $\chi_\infty=1-\chi_0$. For any integer $N\ge s$ and $0\le k\le N$,
Cauchy--Schwarz gives
\[
|\partial_t^k v_{\mathrm{low}}(x,t)|\le
\left(\int_\R\omega(\xi)^{2k}|\chi_0(\xi)|^2
\ang{\xi}^{-2s}\dd\xi\right)^{1/2}
\norm{\ang{\xi}^s a}_{L^2}.
\]
Leibniz's rule on the fixed support of $\zeta_0$ therefore bounds
$\norm{\zeta_0 v_{\mathrm{low}}(x,\cdot)}_{H^N(\R)}$ uniformly in $x$.
For the high-frequency part on $\xi\ge1$, set
$\tau=\omega(\xi)$ and $\sigma_m(\tau)=\sqrt{\tau^2-m^2}$. Then
\[
v_+(x,t)=\int_{\omega(1)}^\infty e^{i\sigma_m(\tau)x}e^{i\tau t}
\chi_\infty(\sigma_m(\tau))a(\sigma_m(\tau))\frac{\tau}{\sigma_m(\tau)}\dd\tau.
\]
Plancherel in $t$ and the inverse substitution yield
\begin{align*}
\norm{v_+(x,\cdot)}_{H^s(\R)}^2
&\lesssim\int_{\omega(1)}^\infty\ang{\tau}^{2s}
|\chi_\infty(\sigma_m(\tau))a(\sigma_m(\tau))|^2
\left(\frac{\tau}{\sigma_m(\tau)}\right)^2\dd\tau\\
&=\int_1^\infty\ang{\omega(\xi)}^{2s}|\chi_\infty(\xi)a(\xi)|^2
\frac{\omega(\xi)}{\xi}\dd\xi
\lesssim_{s,m}\norm{\ang{\xi}^s a}_{L^2}^2.
\end{align*}
The negative spatial branch has the same bound. Multiplication by $\zeta_0$
is bounded on $H^s(\R)$. Combining the low and high frequency estimates
proves \eqref{homtrace}.
\end{proof}

\subsection{The retarded term}
For intuition, an impulse inserted at time $r$ has value $F(x,r)$ just after insertion and value zero just before. Extending this impulse by zero across $r$ creates a jump. The sum of the jumps, however, contributes the primitive $\int_0^t F(x,r)\dd r$. We estimate this primitive after integration and apply the homogeneous trace bound only to the part of each impulse that starts continuously from zero.
For $1/2<s<3/2$ put $\rho=\max(0,s-1)$. For a spinor $F$ on the line or half-line in space set
\[
Z_\rho(F;T)=\sup_x\|\mathbf1_{(0,T)}F(x,\cdot)\|_{H^\rho(\R)^2},
\]
where the time function is extended by zero and the supremum is taken over the spatial domain. In this section we use continuous representatives.

\begin{lemma}[Integrated forcing estimate]\label{inhomogeneous}
Fix $L>0$, $0<T\le L$ and $F\in C([0,T];H^s(\R)^2)$ with $Z_\rho(F;T)<\infty$. The function $W$ of Section~\ref{part2} is continuous into $H^s(\R)^2$ and satisfies
\begin{equation}\label{inhomspatial}
\sup_{0\le t\le T}\|W(t)\|_{H^s(\R)^2}\le\int_0^T\|F(r)\|_{H^s(\R)^2}\dd r.
\end{equation}
Its time traces have causal extensions satisfying
\begin{equation}\label{integrated}
\sup_x\|\widetilde W_x\|_{H^s(\R)^2}\le C_{s,m,L}
\left(\int_0^T\|F(r)\|_{H^s(\R)^2}\dd r+ Z_\rho(F;T)\right).
\end{equation}
\end{lemma}
\begin{proof}
In this proof use $\chi_L(t)=\chi(t/L)$, equal to one on $[-L,L]$.
Unitarity and Minkowski's inequality give \eqref{inhomspatial}; strong continuity follows from the Duhamel formula. For the trace estimate we separate the endpoint term:
\begin{align*}
W(x,t)&=R(x,t)+J(x,t),\\
R(x,t)&=\int_0^t\big[(\mathcal U_m(t-r)F(r))(x)-F(x,r)\big]\dd r,\\
J(x,t)&=\int_0^t F(x,r)\dd r.
\end{align*}
For fixed $x,r$, let
$q_{r,x}(y)=\chi_L(y)[(\mathcal U_m(y)F(r))(x)-F(x,r)]$.
By \eqref{homtrace} and spatial Sobolev embedding,
\[
q_{r,x}(0)=0,\qquad \norm{q_{r,x}}_{H^s(\R)^2}
\le C_{s,m,L}\norm{F(r)}_{H_x^s(\R)^2}.
\]
Lemma~\ref{truncation} gives the same bound for
$q^+_{r,x}=\mathbf 1_{(0,\infty)}q_{r,x}$. Thus the causal extension
\[
\widetilde R_x(t)=\int_0^T q^+_{r,x}(t-r)\dd r
\]
agrees with $R(x,t)$ for $0<t<T$. The integral is a Bochner integral in $H^s(\R)^2$: continuity of $F$ and of translations, together with the bounded cutoff and truncation operators above, ensures strong measurability. Translation invariance and Minkowski's inequality yield
\begin{equation}\label{remainder}
\sup_x\norm{\widetilde R_x}_{H^s(\R)^2}\le C_{s,m,L}\int_0^T\|F(r)\|_{H^s(\R)^2}\dd r.
\end{equation}

To extend the primitive, put $f_x^0=\mathbf 1_{(0,T)}F(x,\cdot)$ and define
\[
\widetilde J_x(t)=\chi_L(t)\int_0^t f_x^0(y)\dd y,\qquad t\in\R.
\]
It is causal and agrees with $J(x,t)$ on $(0,T)$. The local integration estimate
\begin{equation}\label{primitive}
\norm{\chi_L(t)\int_0^t \mathfrak f(y)\dd y}_{H^{1+\rho}(\R)}
\le C_{\rho,\chi_L}\norm{\mathfrak f}_{H^\rho(\R)},\qquad 0\le\rho<1/2,
\end{equation}
holds for $\mathfrak f$ supported in $[0,L]$. Indeed, the primitive is locally in $H^1$, with its local $H^1$ norm bounded by $C\norm{\mathfrak f}_{L^2}$ by Cauchy--Schwarz. Differentiating the cutoff primitive gives the sum of
$\chi_L \mathfrak f$ and $\chi_L'$ times the primitive. The latter is bounded in $H^1$ by the local $H^1$ estimate, while the former is bounded in $H^\rho$. The derivative characterization of $H^{1+\rho}$ proves \eqref{primitive}.

Since $1+\rho\ge s$, adding \eqref{remainder} to the bound on $\widetilde J_x$ proves \eqref{integrated} for the causal extension $\widetilde R_x+\widetilde J_x$.
\end{proof}

\begin{corollary}[Short-time estimate]\label{short}
Let $1/2<s<3/2$, $0<T\le1$, and $F\in C([0,T];H^s(\R)^2)$. Set
\[
\mathfrak X_T(F)=\sup_{0\le t\le T}\norm{F(t)}_{H_x^s(\R)^2},\qquad
\mathfrak Y_T(F)=\sup_{x\in\R}\norm{F(x,\cdot)}_{H_t^s(0,T)^2}.
\]
If $s>1$, assume also that $\mathfrak Y_T(F)<\infty$. Then the same extensions with $L=1$ satisfy
\begin{equation}\label{inhomtrace}
\sup_x\norm{\widetilde W_x}_{H^s(\R)^2}\le C_{s,m}
\begin{cases}
T^{1/2}\mathfrak X_T(F), &1/2<s\le1,\\
T^{3/2-s}\mathfrak X_T(F)+T^{2-s}\mathfrak Y_T(F), &1<s<3/2.
\end{cases}
\end{equation}
The constant is independent of $T$.
\end{corollary}
\begin{proof}
The integral in \eqref{integrated} is bounded by $T\mathfrak X_T(F)$. Here $Z_\rho$ is finite by spatial embedding for $\rho=0$ and by Lemma~\ref{truncation} applied to extensions in time for $\rho>0$. Use $f_x^0$ and $\widetilde J_x$ from the preceding proof.
For $1/2<s\le1$ this gives
\[
\norm{\widetilde J_x}_{H^s(\R)^2}\le C\norm{f_x^0}_{L^2(\R)^2}
\le C_s T^{1/2} \mathfrak X_T(F).
\]
For $1<s<3/2$ put $\rho=s-1\in(0,1/2)$ and write $\mathfrak f(t)=F(x,t)$ on
$(0,T)$. Since $\mathfrak f\in H^1(0,T)^2$, the fractional seminorm of its zero extension satisfies
\begin{align*}
[f_x^0]_{H^\rho(\R)}^2
={}&\int_0^T\int_0^T\frac{|\mathfrak f(t)-\mathfrak f(q)|^2}{|t-q|^{1+2\rho}}\dd q\dd t\\
&+\frac1\rho\int_0^T |\mathfrak f(t)|^2
\big(t^{-2\rho}+(T-t)^{-2\rho}\big)\dd t.
\end{align*}
The second term is at most $C_\rho T^{1-2\rho}\norm{\mathfrak f}_{L^\infty}^2$.
For the first, use
$\int_0^{T-\ell}|\mathfrak f(q+\ell)-\mathfrak f(q)|^2\dd q\le \ell^2\norm{\mathfrak f'}_{L^2(0,T)}^2$
and integrate over $0<\ell<T$ against $2\ell^{-1-2\rho}\dd \ell$.
Including the $L^2$ term and using $T\le1$, we obtain
\[
\norm{f_x^0}_{H^\rho(\R)^2}\le C_\rho\big(
T^{1/2-\rho}\norm{\mathfrak f}_{L^\infty(0,T)^2}
+T^{1-\rho}\norm{\mathfrak f'}_{L^2(0,T)^2}\big).
\]
The restriction norm bounds $\norm{\mathfrak f'}_{L^2(0,T)^2}$ by
$\norm{\mathfrak f}_{H^s(0,T)^2}$. Spatial embedding and \eqref{primitive} now give
\[
\sup_x\norm{\widetilde J_x}_{H^s(\R)^2}\le C_s\big(
T^{3/2-s}\mathfrak X_T(F)+T^{2-s}\mathfrak Y_T(F)\big).
\]
Combining these estimates with \eqref{remainder} yields \eqref{inhomtrace}
for $\widetilde W_x=\widetilde R_x+\widetilde J_x$. Both terms vanish for
negative time, as required.
\end{proof}

\begin{remark}
The retarded factor $\mathbf 1_{\{t>r\}}$ in Duhamel's formula cannot be omitted. For $s>1/2$, truncating an integrand with a nonzero endpoint trace is not bounded in $H^s$. The subtraction in the preceding proof removes this obstruction. For $s>1$, spatial regularity alone cannot in general control the $H^s$ temporal trace: for a nonzero smooth compactly supported
spinor $b(x)$ and $\zeta_1\in C_c^\infty(0,T)$, take
$W_n=n^{-1}\zeta_1(t)e^{int}b(x)$ and define $F_n$ by the forced Dirac equation. Then $F_n$ is bounded in $C_tH_x^s$ while $\norm{W_n(x,\cdot)}_{H_t^s}$ grows like $n^{s-1}$ wherever $b(x)\ne0$.
\end{remark}

\subsection{The half-line problem}\label{sec:linearIBVP}
For $1/2<s<3/2$, put
\begin{align*}
X_T^s&=C([0,T];H^s(0,\infty)^2),\\
Y_T^s&=\left\{\Psi\in X_T^s:\ \sup_{x\ge0}
\norm{\Psi(x,\cdot)}_{H^s(0,T)^2}<\infty\right\},\\
\norm{\Psi}_{Y_T^s}&=\sup_{0\le t\le T}\norm{\Psi(t)}_{H_x^s(0,\infty)^2}
+\sup_{x\ge0}\norm{\Psi(x,\cdot)}_{H_t^s(0,T)^2}.
\end{align*}
We use the continuous representatives supplied by spatial Sobolev embedding. The two suprema in the definition of $Y_T^s$ serve different purposes. The first supplies spatial point values and the data for a restart. The second permits us to evaluate a cubic forcing term as a function of time at a fixed point. Pointwise evaluation of a continuous $H^s_x$ trajectory gives a continuous function of time, but need not give an $H^s_t$ function. To check completeness, suppose $\Psi_n$ is Cauchy in $Y_T^s$. Its limit $\Psi$ in $X_T^s$ is also the uniform limit on the space-time strip by spatial Sobolev embedding. At each fixed $x$, the sequence of time traces converges in $H^s(0,T)^2$ to some $w_x$. Temporal embedding identifies its continuous representative with $\Psi(x,\cdot)$. If $n,k\ge n_0$ gives $\|\Psi_n-\Psi_k\|_{Y_T^s}<\epsilon$, letting $k\to\infty$ in the time norm for each $x$ bounds the error by $\epsilon$ independently of $x$. Taking the supremum proves convergence in the combined norm. We write
\[
\beta_s=\begin{cases}1/2,&1/2<s\le1,\\3/2-s,&1<s<3/2.\end{cases}
\]

\subsection*{Solution concept and characteristic identities}
Throughout the half-line well-posedness results, a solution means a member of $X_T^s$ satisfying the equations in distributions in the open quadrant restricted to $0<t<T$, with $\Psi(0)=g$ in $H^s(\R_+)^2$ and $u(0,t)=h(t)$ pointwise on $[0,T]$. Spatial embedding gives a jointly continuous representative. We impose no temporal Sobolev assumption in the definition of uniqueness.

For clarity, let $P_1,P_2$ denote the full continuous right sides of $D_+u=P_1$, $D_-v=P_2$, including the mass terms. Write $r_0=\max(0,t-x)$ and let $u_*=g_1(x-t)$ for $x\ge t$ and $u_*=h(t-x)$ otherwise. The distributional formulation is equivalent to
\begin{equation}\label{charid}
\begin{aligned}
 u(x,t)&=u_*+\int_{r_0}^t P_1(x-t+r,r)\dd r,\\
 v(x,t)&=g_2(x+t)+\int_0^t P_2(x+t-r,r)\dd r .
\end{aligned}
\end{equation}
Indeed, in coordinates $(y,r)=(x-t,t)$ the first equation reads $\partial_r u(y+r,r)=P_1(y+r,r)$. On a rectangle compactly contained in the transformed domain subtract the continuous primitive from a fixed interior time. The difference has zero distributional $r$-derivative and hence is constant in $r$ for almost every $y$. Continuity extends the identity to every $y$. Cover each interior ray segment by such rectangles and pass to its initial or boundary endpoint by continuity. Compatibility handles $x=t$. The change $y=x+t$ gives the second identity. Conversely, differentiation on the same rectangles in distributions recovers the equations, and the endpoint values follow directly.

\begin{theorem}[Linear well-posedness]\label{linearWP}
Let $m\ge0$, $1/2<s<3/2$, $T_0>0$, and $0<T\le\min(1,T_0)$.
Suppose $g\in H^s(0,\infty)^2$, $h\in H^s(0,T_0)$, and
\begin{equation}\label{corner}h(0)=g_1(0).\end{equation}
For $f\in Y_T^s$, the linear problem \eqref{linear} admits a unique
solution $\mathcal E[g,h;f]\in Y_T^s$, and
\begin{equation}\label{linearestimate}
\norm{\mathcal E[g,h;f]}_{Y_T^s}\le C_{s,m}\left(
\norm{g}_{H^s(0,\infty)^2}+\norm{h}_{H^s(0,T_0)}
+T^{\beta_s}\norm{f}_{Y_T^s}\right).
\end{equation}
If $1/2<s\le1$, it suffices to assume $f\in X_T^s$ and the last term may be replaced by $T^{1/2}\norm{f}_{X_T^s}$. The constants are independent of $T$ and $T_0$. Uniqueness holds in $X_T^s$.
\end{theorem}
\begin{proof}
Extend $g$ and $f$ by even reflection in the spatial variable, writing $G=Eg$ and $F=Ef$. The even reflection operator is bounded from $H^s(0,\infty)$ to $H^s(\R)$ for $0\le s<3/2$. For $0<s<1$ the only extra contribution to the fractional seminorm comes from pairs on opposite sides of zero. For a scalar component $w$ one has
\[
\int_0^\infty\!\int_0^\infty
\frac{|w(x)-w(y)|^2}{(x+y)^{1+2s}}\dd x\dd y
\le\int_0^\infty\!\int_0^\infty
\frac{|w(x)-w(y)|^2}{|x-y|^{1+2s}}\dd x\dd y .
\]
The right side is bounded by the squared restriction norm up to a fixed factor. At $s=1$, the traces match under even reflection and the weak derivative is the odd reflection of $w'$. For $1<s<3/2$ this remains true, and the odd reflection is a difference of two reflected zero extensions at order $s-1<1/2$. Lemma~\ref{truncation} therefore gives the derivative bound. The $L^2$ assertion follows by symmetry. In particular
\begin{align*}
\norm{G}_{H^s(\R)^2}&\le C_s\norm{g}_{H^s(0,\infty)^2},\\
\mathfrak X_T(F)&\le C_s\norm{f}_{X_T^s},\\
\mathfrak Y_T(F)&=\sup_{x\ge0}\norm{f(x,\cdot)}_{H^s(0,T)^2}.
\end{align*}
The last identity is needed only if $s>1$; in that case its right-hand side is finite by hypothesis. Let $\Phi=\mathcal U_m(t)G$ and
$W(t)=\int_0^t \mathcal U_m(t-r)F(r)\dd r$. Lemmas~\ref{homogeneous} and
\ref{inhomogeneous} together with Corollary~\ref{short} show that their restrictions satisfy
\begin{align}
\norm{\Phi|_{x>0}}_{Y_T^s}&\le C_{s,m}\norm{g}_{H^s(0,\infty)^2},\label{phiY}\\
\norm{W|_{x>0}}_{Y_T^s}&\le C_{s,m}T^{\beta_s}\norm{f}_{Y_T^s}.\label{WY}
\end{align}
Moreover, $w_1(0,\cdot)$ has a causal extension $\widetilde w_1$ satisfying
\[
\norm{\widetilde w_1}_{H^s(\R)}\le C_{s,m}T^{\beta_s}\norm{f}_{Y_T^s}.
\]
For $s\le1$ the forcing norm in these estimates can be replaced by $\norm{f}_{X_T^s}$.

Choose $h_e\in H^s(\R)$ extending $h$ on $(0,T_0)$ with norm at most $2\norm{h}_{H^s(0,T_0)}$ (take zero if $h=0$). Set
\[
H_0=\mathbf 1_{(0,\infty)}\chi(t)[h_e(t)-\phi_1(0,t)].
\]
By \eqref{corner} the expression in brackets has zero trace at $t=0$.
Lemma~\ref{truncation} and \eqref{homtrace} give
\[
\norm{H_0}_{H^s(\R)}\le C_{s,m}\big(\norm{h}_{H^s(0,T_0)}+
\norm{g}_{H^s(0,\infty)^2}\big).
\]
The effective causal datum $\widetilde H=H_0-\widetilde w_1$ agrees with
$h-\phi_1(0,\cdot)-w_1(0,\cdot)$ on $(0,T)$ and satisfies
\begin{equation}\label{effectiveH}
\norm{\widetilde H}_{H^s(\R)}\le C_{s,m}\left(
\norm{g}_{H^s(0,\infty)^2}+\norm{h}_{H^s(0,T_0)}
+T^{\beta_s}\norm{f}_{Y_T^s}\right).
\end{equation}
The choice of cutoff is fixed, independently of $T$. Define
\begin{equation}\label{solutionoperator}
\mathcal E[g,h;f]=\Phi|_{x>0}+W|_{x>0}+\mathcal B_m\widetilde H.
\end{equation}
The boundary term satisfies the homogeneous Dirac equations by its Fourier representation (in distributions) and has zero initial data by Lemma~\ref{causal}. Its incoming trace is $\widetilde H$; hence the sum has incoming trace $h$ and initial value $g$. Theorem~\ref{boundarytheorem}
and \eqref{phiY}--\eqref{effectiveH} prove \eqref{linearestimate}.

For uniqueness, let $V=(v_1,v_2)^{\mathsf T}\in X_T^s$ be the difference of two solutions with the same data. It satisfies the homogeneous Dirac system and zero initial and incoming boundary data. Its continuous representative satisfies the characteristic formulas
\begin{align*}
v_1(x,t)&=-im\int_{\max(0,t-x)}^t v_2(x-t+r,r)\dd r,\\
v_2(x,t)&=-im\int_0^t v_1(x+t-r,r)\dd r.
\end{align*}
These formulas follow from the distributional transport equations by the linear change to characteristic coordinates and the fundamental theorem of calculus for a continuous right-hand side, with traces taken by continuity at the initial or incoming boundary. Thus, writing
$d(t)=\max_j\norm{v_j(t)}_{L^\infty}$, we have
$d(t)\le m\int_0^td(r)\dd r$. Gronwall's inequality implies $V=0$.
In particular the solution is independent of all extension choices, and linearity follows from uniqueness.
\end{proof}

\subsection*{An estimate suited to continuation}
It would be tempting to insert the nonlinear forcing directly in \eqref{linearestimate} and try to bound a solution for all time. On a long interval the factor $T^{\beta_s}$ would no longer help. What is needed instead is control of the time integral of the spatial forcing norm. We return to the integrated estimate before the small-time powers were extracted.
\begin{corollary}[Integrated half-line estimate]\label{refinedlinear}
Fix $L>0$ and $0<t\le L$. For compatible $g,h$ of order $s$ on $\R_+$ and $(0,t)$, respectively, and $f\in X_t^s$ with $Z_\rho(f;t)<\infty$, there is a unique solution $U\in Y_t^s$ of \eqref{linear}, and
\begin{equation}\label{integratedhalf}
\|U\|_{Y_t^s}\le C_{s,m,L}\left(\|g\|_{H^s}+\|h\|_{H^s(0,t)}
+\int_0^t\|f(r)\|_{H^s}\dd r+Z_\rho(f;t)\right).
\end{equation}
\end{corollary}
\begin{proof}
Choose $G,F$ by even reflection as in Theorem~\ref{linearWP}. For $0<t\le L$ set
\[
 \mathcal F_t=\int_0^t \|f(r)\|_{H^s(\R_+)^2}\dd r+Z_\rho(f;t).
\]
The integral for $F$ is bounded by a fixed multiple of the one for $f$. Moreover, $F(x,q)=f(|x|,q)$, so $Z_\rho(F;t)=Z_\rho(f;t)$. The two estimates \eqref{inhomspatial} and \eqref{integrated} yield
\[
 \|W|_{x>0}\|_{Y_t^s}+\|\widetilde w_1(0,\cdot)\|_{H^s(\R)}
 \le C_{s,m,L}\mathcal F_t ,
\]
where $\widetilde w_1(0,\cdot)$ denotes the causal extension of the first trace. We use the fixed cutoff $\chi_L$ in the homogeneous estimate \eqref{homtrace}. Thus the bound for $\Phi$ depends on $L$ and $g$ independently of the upper integration limit $t$.

Extend $h$ from $(0,t)$ with norm at most twice its restriction norm and define
\[
 H_c=\mathbf1_{(0,\infty)}\chi_L\big(h_e-\phi_1(0,\cdot)\big)
      -\widetilde w_1(0,\cdot).
\]
Only the difference inside parentheses must be checked at zero. Its trace vanishes by compatibility, whereas the second term already has a causal extension. Lemma~\ref{truncation} and the preceding bounds give
\[
 \|H_c\|_{H^s(\R)}\le C_{s,m,L}
 \big(\|g\|_{H^s}+\|h\|_{H^s(0,t)}+\mathcal F_t\big).
\]
On $(0,t)$ this datum corrects exactly the incoming trace of $\Phi+W$. By Theorem~\ref{boundarytheorem} and Lemma~\ref{causal}, adding $\mathcal B_m H_c$ on the half-line leaves the initial state unchanged and gives \eqref{integratedhalf}. The uniqueness proof of Theorem~\ref{linearWP} applies on every finite interval.
\end{proof}
\section{Local well-posedness}\label{part5}
We first construct the solution in $Y_T^s$, where we can estimate each temporal trace of the nonlinearity. We then prove uniqueness in $X_T^s$ using only the characteristic equations. This distinction ensures that an independently constructed solution with the prescribed spatial regularity agrees with the one obtained here. Write $A=|a|+|b|+|c|$. The scalar terms can be expanded as
\[
Sv=|v|^2u+\bar u v^2,\qquad Su=|u|^2v+\bar v u^2 .
\]
Thus every monomial in $N$ has three factors with coefficient bounded by $2A$.
\begin{theorem}[Nonlinear local well-posedness]\label{localWP}
Let $m\ge0$, $a,b,c\in\R$, $1/2<s<3/2$, and $T_0>0$. Suppose
$g\in H^s(0,\infty)^2$ and $h\in H^s(0,T_0)$ satisfy \eqref{corner}.
Then there exists $0<T\le\min(1,T_0)$, depending only on $s,m,A,T_0$ and
\[M=\norm{g}_{H^s(0,\infty)^2}+\norm{h}_{H^s(0,T_0)},\]
such that \eqref{nonlinear} has a solution
\[
\Psi\in Y_T^s\cap C^1([0,T];H^{s-1}(0,\infty)^2).
\]
This solution is unique in $X_T^s$. On a common local existence interval the solution map is locally Lipschitz continuous from the compatible data space into $Y_T^s$.
\end{theorem}
\begin{proof}
\emph{Product estimates on the two types of slices.}
Since $s>1/2$, the whole-line space $H^s(\R)$ is a Banach algebra. By extension and the restriction norm, the same product bound holds on both $(0,\infty)$ and $(0,T)$ with a constant independent of $T$:
\[
\norm{uv}_{H^s(I)}\le C_s\norm{u}_{H^s(I)}\norm{v}_{H^s(I)},
\qquad I=(0,\infty)\text{ or }(0,T).
\]
Indeed, take arbitrary full-line extensions, apply the whole-line product bound, and take the infimum of their norms. Complex conjugation preserves these norms. Applying the product bound to the spatial and temporal parts of $Y_T^s$ gives
\begin{equation}\label{cubic}
\norm{N(\Psi)}_{Y_T^s}\le C_s A\norm{\Psi}_{Y_T^s}^3.
\end{equation}
For example, for two spinors $(u,v)$ and $(U,V)$,
\[
\bar uv^2-\bar U V^2=\overline{(u-U)}v^2+\bar U(v-V)(v+V).
\]
For either $I=\R_+$ or $I=(0,T)$ this gives
\begin{align*}
 \|\bar u v^2-\bar U V^2\|_{H^s(I)}
 &\le C_s\|u-U\|_{H^s(I)}\|v\|_{H^s(I)}^2\\
 &\quad+C_s\|U\|_{H^s(I)}
 (\|v\|_{H^s(I)}+\|V\|_{H^s(I)})\|v-V\|_{H^s(I)}.
\end{align*}
In the spatial estimate take the supremum over time after applying the inequality. In the temporal estimate take the supremum over $x$. The constants in the two bounds are independent of $T$ because the algebra estimate was proved using the restriction norm. Telescoping each of the other monomials in the same way and using $2pq\le p^2+q^2$ gives
\begin{equation}\label{lipschitz}
\begin{split}
\norm{N(\Psi)-N(\widetilde\Psi)}_{Y_T^s}
\le C_s A\big(\norm{\Psi}_{Y_T^s}^2
+\norm{\widetilde\Psi}_{Y_T^s}^2\big)\norm{\Psi-\widetilde\Psi}_{Y_T^s}.
\end{split}
\end{equation}
The spatial part is continuous in time by the spatial algebra estimate, so $N$ maps $Y_T^s$ into itself.

\smallskip\noindent\emph{Construction.} Define $\mathcal T(\Psi)=\mathcal E[g,h;N(\Psi)]$.
Theorem~\ref{linearWP} and \eqref{cubic}--\eqref{lipschitz} yield
\begin{align*}
\norm{\mathcal T(\Psi)}_{Y_T^s}
&\le C_0 M+C_1T^{\beta_s}\norm{\Psi}_{Y_T^s}^3,\\
\norm{\mathcal T(\Psi)-\mathcal T(\widetilde\Psi)}_{Y_T^s}
&\le C_1T^{\beta_s}\big(\norm{\Psi}_{Y_T^s}^2+
\norm{\widetilde\Psi}_{Y_T^s}^2\big)\norm{\Psi-\widetilde\Psi}_{Y_T^s},
\end{align*}
with constants independent of $T$. In the second estimate, the initial and boundary data cancel by linearity of $\mathcal E$. Put $R=2C_0M+1$ and take $T\le\min(1,T_0)$ so small that $C_1T^{\beta_s}R^2\le1/4$. This is possible because $\beta_s>0$. To see the uniformity of the lifespan on bounded sets, replace $M$ in the definition of $R$ by any common bound $M_0$. For $\|\Psi\|_{Y_T^s}\le R$,
\[
 \|\mathcal T(\Psi)\|_{Y_T^s}\le C_0M_0+C_1T^{\beta_s}R^3
 \le R/2+R/4<R.
\]
On this closed ball the difference estimate gives the contraction factor $2C_1T^{\beta_s}R^2\le1/2$. The input of each iterate is the original pair $(g,h)$, so no supplementary trace condition is needed on the trial functions. Banach's theorem gives a fixed point solving \eqref{nonlinear}.

\smallskip\noindent\emph{Uniqueness without assuming temporal traces.} Suppose $\Psi,\widetilde\Psi\in X_T^s$
solve the same IBVP. Spatial Sobolev embedding gives a uniform bound $K$ for both spinors in $L^\infty$ on $[0,T]$. The pointwise difference of the nonlinearities is bounded by $CAK^2|\Psi-\widetilde\Psi|$. Let $\Delta$ denote the difference and put $\Delta N_j=N_j(\Psi)-N_j(\widetilde\Psi)$. The initial and incoming data cancel in \eqref{charid}, giving
\begin{align*}
 \Delta u(x,t)&=\int_{\max(0,t-x)}^t[-im\Delta v+\Delta N_1](x-t+r,r)\dd r,\\
 \Delta v(x,t)&=\int_0^t[-im\Delta u+\Delta N_2](x+t-r,r)\dd r .
\end{align*}
The formulas apply because time continuity into $H^s$ gives joint continuity of the fields and the polynomial right sides. Bounding each integral by the integral of the spatial supremum and enlarging the first interval to $[0,t]$ yields
\[
d(t)\le C(m+AK^2)\int_0^td(r)\dd r,\qquad
d(t)=\max_j\norm{\psi_j(t)-\widetilde\psi_j(t)}_{L^\infty}.
\]
Gronwall's inequality implies equality of the solutions in $X_T^s$.

\smallskip\noindent\emph{Dependence and time differentiability.}
For two compatible data sets $(g,h)$ and $(\widetilde g,\widetilde h)$ in a bounded subset of the data space, choose a common $R,T$ satisfying the same contraction condition. By \eqref{linearestimate} and \eqref{lipschitz},
\begin{align*}
\norm{\Psi-\widetilde\Psi}_{Y_T^s}
&\le C_0\big(\norm{g-\widetilde g}_{H^s(0,\infty)^2}
+\norm{h-\widetilde h}_{H^s(0,T_0)}\big)\\
&\quad+2C_1T^{\beta_s}R^2\norm{\Psi-\widetilde\Psi}_{Y_T^s}.
\end{align*}
Absorbing the last term proves local Lipschitz continuity. Finally the right-hand side of the evolution equation lies in $C([0,T];H^{s-1}(0,\infty)^2)$, so the distributional time derivative has this regularity and $\Psi$ is continuously differentiable with values in $H^{s-1}$. This completes the proof.
\end{proof}

\begin{remark}[Scope of the local theorem]
At $s=1/2$ the algebra and pointwise trace arguments above cease to apply. The upper endpoint $s=3/2$ is not included. Already for the massless
linear incoming equation, zero initial data and $h(t)=t$ produce
$\psi_1(x,t)=(t-x)_+$, which has a jump in its first spatial derivative and is not in $H^{3/2}(0,\infty)$ for $t>0$. For $s>3/2$, further corner conditions are required; in the nonlinear problem the first is
\[
h'(0)=-g_1'(0)-im g_2(0)+N_1(g(0)).
\]
At $s=3/2$, the first derivatives have Sobolev order $1/2$ and need not have pointwise traces at the corner, so the displayed pointwise condition is not a formulation of compatibility at the critical index. The critical endpoint and higher-order compatibility theory are outside the scope of the present local result.
\end{remark}

\section{Charge flux and characteristic amplitude bounds}\label{part6}
A bound on the total charge alone gives no pointwise bound on the wave. A pulse may become higher and narrower while retaining its $L^2$ norm. We shall use the same conservation law a second time, with a moving endpoint. An observer traveling with $u$ sees the $v$ wave pass with relative speed two. The integrated intensity seen by this observer is the quantity that enters the amplitude equation for $u$.

\subsection{The charge crossing a moving point}
Here $\|\cdot\|_2$ and $\|\cdot\|_\infty$ denote the spatial $L^2$ and $L^\infty$ norms on $\R_+$ unless a time interval is displayed. For a spinor the $L^2$ norm uses the Euclidean norm of its values. Fix a horizon $T>0$. All assertions below concern $0\le t\le T$ in the interval of existence of a local solution. Define
\[
E_T=\|g\|_2^2+\|h\|_{L^2(0,T)}^2,\qquad
D_T^{\rm in}=\max\{\|g_1\|_\infty,\|g_2\|_\infty,\|h\|_{L^\infty(0,T)}\}.
\]
The charge identity bounds the total amount of charge present at one time. To estimate the scalar interaction we need the amount crossing an individual ray.

\begin{lemma}[Charge and characteristic flux]\label{flux}
For every such $t$,
\begin{equation}\label{balance}
\|\Psi(t)\|_2^2+\int_0^t|v(0,r)|^2\dd r
=\|g\|_2^2+\int_0^t|h(r)|^2\dd r .
\end{equation}
For $x\ge0$ put $r_0=\max(0,t-x)$ and $X_\pm(r)=x\mp(t-r)$. Then
\begin{equation}\label{ray}
\int_{r_0}^t |v(X_+(r),r)|^2\dd r\le E_T/2,\qquad
\int_0^t |u(X_-(r),r)|^2\dd r\le E_T/2 .
\end{equation}
\end{lemma}
\begin{proof}
The characteristic formulas \eqref{charid} permit differentiation along the two families of rays even when neither partial derivative is continuous separately. On an incoming ray,
\begin{align*}
 D_+|u|^2
 &=2\operatorname{Re}(\bar u D_+u)\\
 &=2\operatorname{Re}\left(2i(a|u|^2+b|v|^2)|u|^2+i(cS-m)\bar u v\right).
\end{align*}
The first term inside the real part is purely imaginary. The second contains the real factor $cS-m$. The analogous expression for $v$ contains $\bar v u$ in place of $\bar u v$. Taking real parts gives
\[
D_+|u|^2=2(m-cS)\operatorname{Im}(\bar u v),\qquad
D_-|v|^2=-2(m-cS)\operatorname{Im}(\bar u v).
\]
These identities also hold distributionally by integration in characteristic coordinates. Hence $e=|u|^2+|v|^2$ and $j=|u|^2-|v|^2$ satisfy $\partial_t e+\partial_xj=0$. Both are jointly continuous and continuous in time into $L^1$.

For a smooth solution the flux past a point moving at speed $y'$ would follow by differentiating the integral of $e$ to its right. The local law contributes $j$ at the left endpoint, and the motion of that endpoint contributes $-y'e$. We justify the integrated formula because the solution available from the local theory need only have $s$ slightly above $1/2$.
For an affine path $y(r)\ge0$ on $[p,q]$ let $F_y(r)=\int_{y(r)}^\infty e(z,r)\dd z$. We claim
\begin{equation}\label{moving}
 F_y(q)-F_y(p)=\int_p^q (j-y'e)(y(r),r)\dd r.
\end{equation}
To justify the moving endpoint at this regularity, take a smooth nondecreasing $\vartheta$ equal to zero on $(-\infty,1]$ and one on $[2,\infty)$. Choose a smooth cutoff $\zeta$ equal to one on $[0,1]$ and zero on $[2,\infty)$. Test the conservation law with
$\varphi=\vartheta((z-y(r))/\epsilon)\zeta(z/R)$ and a smooth approximation of the time interval. The test vanishes near the spatial boundary even when $y=0$. Continuity in $L^1$ supplies the time endpoints. The difference of the two endpoint integrals of $e\varphi$ equals
\[
\int_p^q\!\int_0^\infty
\left[\epsilon^{-1}\vartheta'((z-y)/\epsilon)\zeta(z/R)(j-y'e)
+R^{-1}\vartheta((z-y)/\epsilon)\zeta'(z/R)j\right]\dd z\dd r.
\]
For $R>\max_{[p,q]} y+2$ and $0<\epsilon<1$, the factor $\zeta$ is one on the support of the first derivative of the near cutoff. Put $\mathfrak j(z,r)=j(z,r)-y'(r)e(z,r)$. Substitution of $\lambda=(z-y(r))/\epsilon$ gives
\[
 \int_0^\infty\epsilon^{-1}\vartheta'((z-y(r))/\epsilon)\mathfrak j(z,r)\dd z
 =\int_1^2\vartheta'(\lambda)\mathfrak j(y(r)+\epsilon\lambda,r)\dd\lambda .
\]
Uniform continuity on a compact neighborhood of the path and $\int_1^2\vartheta'=1$ yield convergence to $\mathfrak j(y(r),r)$ uniformly in $r$. For the far cutoff use $|j|\le e$ to bound its contribution by
\[
 \frac{\|\zeta'\|_\infty}{R}\int_p^q\|\Psi(r)\|_2^2\dd r .
\]
This tends to zero by continuity into $L^2$ on the local existence interval. At the two time endpoints dominated convergence applies since the density is integrable. Taking $\epsilon\downarrow0$ first and then $R\to\infty$ proves \eqref{moving} without a prescribed value at spatial infinity.

We apply the identity to three paths. With $y=0$, the current through the boundary is $|h(r)|^2-|v(0,r)|^2$, which gives \eqref{balance}. Positivity of $e$ then implies
\[
 0\le F_y(r)\le\|\Psi(r)\|_2^2\le E_T
\]
for every admissible path and time. With $y=X_+$, its velocity is $1$ and $j-e=-2|v|^2$. Its starting point is either on the initial line or at the boundary. In both cases
\[
 2\int_{r_0}^t|v(X_+(r),r)|^2\dd r=F_{X_+}(r_0)-F_{X_+}(t)\le E_T.
\]
Finally $X_-$ has velocity $-1$ and starts at $x+t$ on the initial line. Here $j+e=2|u|^2$, so the endpoint difference has the opposite order,
\[
 2\int_0^t|u(X_-(r),r)|^2\dd r=F_{X_-}(t)-F_{X_-}(0)\le E_T .
\]
This proves both assertions in \eqref{ray}.
\end{proof}

\subsection{How the flux controls the amplitude}
If the nonlinear terms were estimated by their absolute values from the outset, the incoming estimate would contain an integral of $|u|^3$ along the very ray on which we wish to bound $u$. The first estimate in \eqref{ray} controls $|v|^2$ there. The following calculation shows why this is sufficient.
\begin{lemma}[Amplitude estimate]\label{globalamp}
Writing $B_*(t)=\max\{\|u(t)\|_\infty,\|v(t)\|_\infty\}$, we have
\begin{equation}\label{amplitude}
B_*(t)\le K_T^{\rm flux}:=\left(D_T^{\rm in}+m\sqrt{TE_T/2}\right)\exp(|c|E_T/2).
\end{equation}
If $c=0$ we also have $B_*(t)\le D_T^{\rm in} e^{mt}$.
\end{lemma}
\begin{proof}
The incoming equation reads
\[
D_+u=i[2a|u|^2+(2b+c)|v|^2]u-imv+ic\bar u v^2 .
\]
For the incoming ray ending at $(x,t)$ define
\[
 \vartheta_+(q)=\int_{r_0}^q
 [2a|u|^2+(2b+c)|v|^2](X_+(r),r)\dd r .
\]
The phase factor $e^{-i\vartheta_+}$ has modulus one. By the product rule on this ray,
\[
\frac{d}{dq}\left(e^{-i\vartheta_+(q)}u(X_+(q),q)\right)
=e^{-i\vartheta_+(q)}(-imv+ic\bar u v^2)(X_+(q),q).
\]
Write $U,V$ for the moduli of $u,v$ on this ray. Its initial value for $u$ is $g_1(x-t)$ if $x\ge t$ and $h(t-x)$ otherwise. Hence
\[
U(q)\le D_T^{\rm in}+m\int_{r_0}^q V(r)\dd r
+|c|\int_{r_0}^q V(r)^2U(r)\dd r .
\]
Cauchy--Schwarz and the first bound in \eqref{ray} give
\[
 m\int_{r_0}^q V(r)\dd r
 \le m(q-r_0)^{1/2}\left(\int_{r_0}^q V(r)^2\dd r\right)^{1/2}
 \le m\sqrt{TE_T/2}.
\]
Thus the unknown $U$ enters linearly under an integral with nonnegative coefficient $|c|V^2$. Gronwall's inequality along the ray yields
\[
 U(t)\le \left(D_T^{\rm in}+m\sqrt{TE_T/2}\right)
 \exp\!\left(|c|\int_{r_0}^t V(r)^2\dd r\right)
 \le K_T^{\rm flux}.
\]

On the outgoing ray the expansion of $Su$ instead gives
\[
 D_-v=i[2a|v|^2+(2b+c)|u|^2]v-imu+ic\bar v u^2 .
\]
Remove the real phase by integrating the coefficient in brackets from $0$ to $q$ along $X_-$. Write $U_-(r)=|u(X_-(r),r)|$ and $V_-(r)=|v(X_-(r),r)|$. The starting value is now always determined by $g_2$. Hence
\[
 V_-(q)\le |g_2(x+t)|+m\int_0^q U_-(r)\dd r
       +|c|\int_0^q U_-(r)^2 V_-(r)\dd r .
\]
The second estimate of \eqref{ray} bounds the two integrals of $U_-$ and $U_-^2$ needed for Cauchy--Schwarz and Gronwall. We obtain $V_-(t)\le K_T^{\rm flux}$. Taking the supremum in $x$ proves \eqref{amplitude}. Both arguments work at zeros of either component.

When $c=0$ the terms containing the unknown amplitude under the weighted integrals disappear. Bounding the mass terms by the instantaneous maximum gives
\[
 B_*(t)\le D_T^{\rm in}+m\int_0^t B_*(r)\dd r.
\]
Gronwall now gives $B_*(t)\le D_T^{\rm in}e^{mt}$.
\end{proof}

\begin{remark}
For $m=c=0$ the amplitudes are transported exactly. In particular, when $g=0$ and only $a$ is nonzero, one can read off the solution in the illuminated part of the half-line,
\[
 u(x,t)=h(t-x)\exp\!\big(2iax|h(t-x)|^2\big),\qquad v(x,t)=0
 \quad(0<x<t).
\]
For $x>t$ both components vanish. The amplitude is bounded by the amplitude of the input, but the phase accumulated over a distance $x$ depends on that input. For a smooth nonconstant envelope, differentiating the phase can produce a factor proportional to $x$. This simple example illustrates why amplitude control and control of derivatives require separate arguments.
\end{remark}

\section{Global Sobolev estimates and continuation}\label{part7}
The amplitude bound controls two factors of a cubic term. The remaining difficulty in \eqref{integratedhalf} is the time norm of its third factor. We first estimate it at order $\rho=\max(0,s-1)<1/2$, where cutting off a ray at its starting time is bounded.

To see the role of the lower order, recall the primitive in the proof of Lemma~\ref{inhomogeneous}. For $s\le1$ an $L^2$ bound in time on the integrand suffices. For $1<s<3/2$ it suffices to control $s-1$ temporal derivatives of that integrand. In both cases the required order is strictly below the threshold at which a jump is excluded from the Sobolev space. This allows us to estimate the individual pieces of a characteristic formula after extending them by zero, before imposing any matching condition at the point where a ray meets the boundary.

\subsection{Spatial and temporal estimates below the trace threshold}

\begin{lemma}[Transport estimate]\label{transport}
Let $0\le\rho<1/2$. Suppose a continuous spinor $V$ satisfies the characteristic formulas for $D_+v_1=P_1$, $D_-v_2=P_2$ with initial data $g$, incoming datum $h$ and $P\in L^1(0,t;H^\rho(\R_+)^2)$. Then
\begin{equation}\label{low}
\sup_{0\le q\le t}\|V(q)\|_{H^\rho}+Z_\rho(V;t)
\le C_\rho\left(\|g\|_{H^\rho}+\|h\|_{H^\rho(0,t)}
+\int_0^t\|P(r)\|_{H^\rho}\dd r\right)
\end{equation}
whenever the right side is finite. The constant is independent of $t$.
\end{lemma}
\begin{proof}
Use superscript $0$ for zero extension in the spatial variable for $g,P$ and in time for $h$. Away from the corner ray we have
\begin{align*}
v_1(x,q)&=g_1^0(x-q)+h^0(q-x)+\int_0^q P_1^0(x-q+r,r)\dd r,\\
v_2(x,q)&=g_2^0(x+q)+\int_0^q P_2^0(x+q-r,r)\dd r .
\end{align*}
If $q<x$ then $h^0(q-x)=0$ and the incoming value comes from the initial profile. If $q>x$ then $g_1^0(x-q)=0$ and the boundary signal supplies the incoming value. In the latter case $P_1^0(x-q+r,r)$ is zero for $r<q-x$, which recovers the shorter interval of integration in \eqref{charid}. The value assigned to each separate extension at zero is immaterial for the Sobolev norms.

\smallskip\noindent\emph{A snapshot at fixed $q$.}
Translations and reflections are isometries on $H^\rho(\R)$. For the first forcing term, Minkowski's inequality gives
\begin{align*}
 \left\|\int_0^q P_1^0(\cdot-q+r,r)\dd r\right\|_{H^\rho(\R)}
 &\le \int_0^q\|P_1^0(\cdot,r)\|_{H^\rho(\R)}\dd r\\
 &\le C_\rho\int_0^q\|P_1(r)\|_{H^\rho(\R_+)}\dd r .
\end{align*}
For the boundary term $\|h^0(q-\cdot)\|_{H^\rho(\R)}=\|h^0\|_{H^\rho(\R)}\le C_\rho\|h\|_{H^\rho(0,t)}$. The translated initial terms have the same kind of bound. The second component uses only translations of the initial and forcing terms. Restricting to $x>0$ and taking the supremum over $q$ proves the spatial estimate.

\smallskip\noindent\emph{A time record at fixed $x$.}
The upper integration limit now varies with the variable in which we measure regularity. For $q\in(0,t)$ write the first forced term as
$\int_0^t\mathbf1_{\{q>r\}}P_1^0(x+r-q,r)\dd r$. For each $r$,
\[
\|\mathbf1_{\{q>r\}}P_1^0(x+r-q,r)\|_{H_q^\rho(\R)}
\le C_\rho\|P_1(\cdot,r)\|_{H^\rho(\R_+)} .
\]
Indeed the untruncated function of $q$ is a translated reflection of the spatial function $P_1^0(\cdot,r)$. The multiplier bound is independent of $r$. For the second component the corresponding integrand is $\mathbf1_{\{q>r\}}P_2^0(x+q-r,r)$, which uses a translation. Both are strongly measurable in $r$ as $H^\rho$-valued functions. For example, one may first form the reflected function of $q-r$, multiply at the fixed endpoint zero and then translate by $r$. The bounded operators and strongly continuous translations preserve measurability.

Apply Minkowski on $(0,t)$ in $r$ and multiply the resulting whole-line time function by $\mathbf1_{(0,t)}$. The uniform interval multiplier bound gives
\begin{align*}
 \|\mathbf1_{(0,t)}v_1(x,\cdot)\|_{H^\rho(\R)}
 &\le C_\rho\left(\|g_1\|_{H^\rho(\R_+)}+\|h\|_{H^\rho(0,t)}
 +\int_0^t\|P_1(r)\|_{H^\rho(\R_+)}\dd r\right),\\
 \|\mathbf1_{(0,t)}v_2(x,\cdot)\|_{H^\rho(\R)}
 &\le C_\rho\left(\|g_2\|_{H^\rho(\R_+)}
 +\int_0^t\|P_2(r)\|_{H^\rho(\R_+)}\dd r\right).
\end{align*}
At $x=0$ the incoming trace is $h$ and the outgoing formula extends to the endpoint by the characteristic hypothesis. Taking the supremum in $x$ completes \eqref{low}.
\end{proof}

\subsection{Joining successive intervals}
At order $s>1/2$ we can no longer extend two adjacent time records by zero separately. Their common value at the joining time allows us to truncate their difference. This point will be used both in continuation and in comparing two solutions.
\begin{lemma}[Gluing temporal traces]\label{traceglue}
Let $1/2<s<3/2$ and $t_0<t_1<t_2$. If $u_-\in H^s(t_0,t_1)$ and
$u_+\in H^s(t_1,t_2)$ have equal traces at $t_1$, their concatenation $u$
belongs to $H^s(t_0,t_2)$ and satisfies
\[
\norm{u}_{H^s(t_0,t_2)}\le C_s(\norm{u_-}_{H^s(t_0,t_1)}+
\norm{u_+}_{H^s(t_1,t_2)}).
\]
The constant is independent of the lengths of the intervals. The estimate
holds componentwise and hence uniformly in a spatial parameter.
\end{lemma}
\begin{proof}
Choose full-line extensions $U_\pm$ with norms at most twice the
respective restriction norms. Their difference vanishes at $t_1$.
The function $U_-+\mathbf 1_{(t_1,\infty)}(U_+-U_-)$ is an extension
of the concatenation. Indeed, on the right of $t_1$ the second summand changes the first extension into $U_+$. Its only possible new jump would occur at $t_1$, where $U_+-U_-$ has zero trace. By Lemma~\ref{truncation} translated to $t_1$,
\[
 \|u\|_{H^s(t_0,t_2)}
 \le \|U_-\|_{H^s(\R)}+C_s\|U_+-U_-\|_{H^s(\R)} .
\]
The extension bounds give the asserted inequality. Translation does not affect the multiplier bound, so neither subinterval length enters the constant.

\end{proof}

\subsection{From the amplitude bound to global existence}
In \eqref{integratedhalf} the time trace of the forcing occurs outside the integral. We first estimate this term at order $\rho$ so that the subsequent high-order inequality has only the spatial norm under its integral.
\begin{theorem}[Large-data global well-posedness]\label{globalWP}
Suppose $m\ge0$, $a,b,c\in\R$, $1/2<s<3/2$, $g\in H^s(\R_+)^2$, $h\in H^s(0,T)$ for every $T>0$ and $h(0)=g_1(0)$. There is a unique global solution of \eqref{nonlinear} in $C([0,\infty);H^s(\R_+)^2)$. It is continuously differentiable into $H^{s-1}(\R_+)^2$, satisfies \eqref{balance} and \eqref{amplitude}, and belongs to $Y_T^s$ for every finite $T$. The solution map into $Y_T^s$ is Lipschitz on bounded sets of compatible data on that interval.

Put $K_T=K_T^{\rm flux}$ for $c\ne0$ and $K_T=\min(K_T^{\rm flux},D_T^{\rm in} e^{mT})$ for $c=0$. With $Q_T=AK_T^2$ and $M_T=\|g\|_{H^s}+\|h\|_{H^s(0,T)}$ one has
\begin{equation}\label{globalbound}
\|\Psi\|_{Y_T^s}\le C_{s,m,T}(1+Q_T)M_T
\exp\!\left(C_{s,m,T}(m+Q_T)T\right).
\end{equation}
\end{theorem}
\begin{proof}
Theorem~\ref{localWP} and Lemma~\ref{traceglue} give a maximal solution on $[0,T_{\max})$ by uniqueness and gluing. Fix $T>0$ and take $0<t<T_{\max}$ with $t\le T$. We derive bounds independent of $t$.

All the estimates up to the continuation step concern the existing local solution. In particular $K_T$ uses only the prescribed data up to $T$ and is meaningful even if $T$ exceeds the current lifespan. The amplitude estimate gives
\[
 \sup_{0\le q\le t}\max(\|u(q)\|_\infty,\|v(q)\|_\infty)\le K_T .
\]
Below we suppress $\R_+$ and the product dimension in spatial Sobolev norms.

\smallskip\noindent\emph{Tame estimates.}
For $r>0$ the inhomogeneous fractional product inequality \cite{go} gives
\[
\|fg\|_{H^r(\R)}\le C_r(\|f\|_\infty\|g\|_{H^r(\R)}+
\|g\|_\infty\|f\|_{H^r(\R)}).
\]
At order zero use H\"older's inequality. Even reflection preserves the supremum norm and is bounded for $0\le r<3/2$ as in Theorem~\ref{linearWP}. Applying the product estimate twice yields
\[
 \|f_1 f_2 f_3\|_{H^r}
 \le C_r\sum_{\ell=1}^3\|f_\ell\|_{H^r}
       \prod_{j\ne\ell}\|f_j\|_\infty .
\]
For instance the part of the scalar term that exchanges amplitude satisfies
\begin{align*}
 \|\bar u v^2\|_{H^r}
 &\le C_r\big(\|u\|_{H^r}\|v\|_\infty^2+
       2\|u\|_\infty\|v\|_\infty\|v\|_{H^r}\big)\\
 &\le C_r K_T^2\big(\|u\|_{H^r}+\|v\|_{H^r}\big).
\end{align*}
The phase terms obey the same estimate. Thus the amplitude bound has replaced two of the three high norms in the local cubic estimate. Summing over the monomials and recalling $Q_T=AK_T^2$ gives
\begin{equation}\label{tame}
\|N(\Psi(q))\|_{H^r}\le C_sQ_T\|\Psi(q)\|_{H^r},\qquad r=\rho,s.
\end{equation}
For fixed $x$, the identity
$\mathbf1_{(0,t)}N(\Psi)=N(\mathbf1_{(0,t)}\Psi)$
allows the same argument on the whole time line. Thus
\begin{equation}\label{timete}
Z_\rho(N(\Psi);t)\le C_s Q_T Z_\rho(\Psi;t).
\end{equation}
These quantities are finite by local membership in $Y_t^s$ and Lemma~\ref{truncation}. The two $L^\infty$ factors are supplied by Lemma~\ref{globalamp}. To be explicit, writing $w_j(q)=\mathbf1_{(0,t)}(q)\psi_j(x,q)$, the three-factor bound applies on $\R$ since $\|w_j\|_\infty\le K_T$ and $w_j\in H^\rho(\R)$. We never use an algebra estimate at order $\rho$. Such an estimate would fail in this range.

\smallskip\noindent\emph{First Gronwall estimate.}
Let $L_\rho(t)=\sup_{0\le q\le t}\|\Psi(q)\|_{H^\rho}$ and put
$M_{\rho,T}=\|g\|_{H^\rho}+\|h\|_{H^\rho(0,T)}\le M_T$. For this step move the mass term to the right of the two transport equations, so that $P=-im(v,u)^{\mathsf T}+N(\Psi)$. By \eqref{tame},
\[
 \|P(q)\|_{H^\rho}
 \le m\|\Psi(q)\|_{H^\rho}+C_sQ_T\|\Psi(q)\|_{H^\rho}
 \le C_s(m+Q_T)L_\rho(q).
\]
Use Lemma~\ref{transport} with this $P$ and restrict $h$ from $(0,T)$ to $(0,t)$. Enlarging the constant to cover both terms gives
\[
L_\rho(t)+Z_\rho(\Psi;t)
\le C_s M_{\rho,T}+C_s(m+Q_T)\int_0^t L_\rho(q)\dd q.
\]
Set $\Lambda_0=C_sM_{\rho,T}$ and $\Lambda_1=C_s(m+Q_T)$. Dropping the nonnegative trace term gives $L_\rho(q)\le \Lambda_0 e^{\Lambda_1q}$ by Gronwall. Substitution into the original inequality, with the trace term retained, gives
\[
 L_\rho(t)+Z_\rho(\Psi;t)\le \Lambda_0+\Lambda_1\int_0^t \Lambda_0 e^{\Lambda_1q}\dd q=\Lambda_0e^{\Lambda_1t}.
\]
This calculation includes $\Lambda_1=0$. Consequently, using $M_{\rho,T}\le M_T$,
\[
L_\rho(t)+Z_\rho(\Psi;t)\le C_s M_T e^{C_s(m+Q_T)t}.
\]
By \eqref{timete} we have in particular
\begin{equation}\label{closedtrace}
 Z_\rho(N(\Psi);t)\le C_sQ_T M_T e^{C_s(m+Q_T)t}.
\end{equation}
The right side now involves no unknown high-order norm. This is the reason for first working below the trace threshold.

\smallskip\noindent\emph{Second Gronwall estimate.}
Return to the linear Dirac evolution, this time keeping the mass in the linear operator. The forcing is $N(\Psi)$ alone. By linear uniqueness, \eqref{integratedhalf} applies to $\Psi$ with $L=T$. Put $X(t)=\sup_{0\le q\le t}\|\Psi(q)\|_{H^s}$. The integral term is estimated by \eqref{tame} at order $s$, and the term outside the integral by \eqref{closedtrace}. Thus, writing $C=C_{s,m,T}$,
\begin{align*}
 X(t)\le\|\Psi\|_{Y_t^s}
 &\le C M_T+C Q_T\int_0^t X(q)\dd q
          +C Q_T M_T e^{C_s(m+Q_T)t}.
\end{align*}
Enlarging $C$ once, we obtain
\[
X(t)\le\|\Psi\|_{Y_t^s}\le F_T(t)+CQ_T\int_0^t X(q)\dd q,\quad
F_T(t)=C(1+Q_T)M_T e^{C(m+Q_T)t}.
\]
For fixed $t$, the function $F_T$ is nondecreasing on $[0,t]$. Hence for $0\le r\le t$,
\[
 X(r)\le F_T(t)+\Lambda_2\int_0^r X(q)\dd q,\qquad \Lambda_2=CQ_T .
\]
Gronwall yields $X(r)\le F_T(t)e^{\Lambda_2r}$. To recover the full temporal estimate, use this bound in the inequality for $Y_t^s$ before discarding its trace contribution. It gives
\[
 \|\Psi\|_{Y_t^s}\le F_T(t)+\Lambda_2F_T(t)\int_0^t e^{\Lambda_2q}\dd q
                  =F_T(t)e^{\Lambda_2t}.
\]
The constant in the exponent can be increased to absorb $\Lambda_2$ since $Q_T\le m+Q_T$. This proves the bound in \eqref{globalbound} on every subinterval of existence, with the same right side.

\smallskip\noindent\emph{Continuation.}
Suppose $T_{\max}<\infty$ and fix $T=T_{\max}+1$. At time $d<T_{\max}$ restart with initial state $\Psi(d)$ and boundary signal $h_d(q)=h(d+q)$ for $0<q<1$. The corner condition holds since $u(0,d)=h(d)=h_d(0)$. The preceding bound and contractivity under restriction imply
\[
 \|\Psi(d)\|_{H^s}+\|h_d\|_{H^s(0,1)}
 \le C_{s,m,T}(1+Q_T)M_T e^{C_{s,m,T}(m+Q_T)T}
     +\|h\|_{H^s(0,T)} .
\]
The bound is independent of $d$. Theorem~\ref{localWP}, with boundary horizon one, supplies a common lifespan $\delta>0$. Choose $d$ so that $d+\delta>T_{\max}$. Unconditional uniqueness identifies the restarted solution with the existing one on the overlap. Their spatial values agree at $d$, so the temporal traces match there for every $x$. Lemma~\ref{traceglue} gives membership in the combined space across the join. This extends the solution beyond $T_{\max}$, a contradiction.

Taking $t=T$ in the a priori estimate now proves \eqref{globalbound} for each finite $T$. The local time differentiability persists at every restart because the right side of the evolution equation is continuous into $H^{s-1}$ across the join. Uniqueness on any finite interval follows from the characteristic difference estimate of Theorem~\ref{localWP}.

\smallskip\noindent\emph{Dependence on the data.}
For fixed $T$, bounded compatible data give a common bound $R_T$ in $Y_T^s$ by Sobolev embedding and \eqref{globalbound}. On any subinterval $I=[d,d+\delta]$ of length $\delta\le1$, restriction preserves that bound. With $\Delta$ denoting differences and $Y_I^s$ the translated norm, \eqref{linearestimate} and \eqref{lipschitz} give
\[
\|\Delta\Psi\|_{Y_I^s}\le C_0(\|\Delta\Psi(d)\|_{H^s}+\|\Delta h\|_{H^s(0,T)})
+2C_1\delta^{\beta_s} R_T^2\|\Delta\Psi\|_{Y_I^s}.
\]
Choose a common partition $0=t_0<\cdots<t_n=T$ on which all lengths are at most one and the last coefficient is at most $1/2$. Put
\[
 d_j=\|\Delta\Psi(t_j)\|_{H^s},\qquad
 \epsilon_h=\|\Delta h\|_{H^s(0,T)},\qquad I_j=[t_j,t_{j+1}].
\]
Absorbing the final term on $I_j$ yields
\[
 d_{j+1}\le\|\Delta\Psi\|_{Y_{I_j}^s}\le 2C_0(d_j+\epsilon_h).
\]
For example, iterating with $\Lambda_*=2C_0$ gives
\[
 d_j\le \Lambda_*^j d_0 +\Lambda_*\epsilon_h\sum_{k=0}^{j-1}\Lambda_*^k .
\]
The partition size depends only on the data bound, the horizon and the fixed parameters. Thus the same multiple of $d_0+\epsilon_h$ controls every local difference norm. Taking the maximum gives the spatial estimate. For the temporal estimate, at each fixed $x$ the traces from the adjacent intervals agree by spatial embedding. Apply Lemma~\ref{traceglue} successively at the partition points. The resulting constant is independent of $x$, so taking the supremum gives the desired bound in $Y_T^s$.
\end{proof}

\begin{corollary}[Finite incoming charge]
Under the assumptions of Theorem~\ref{globalWP}, if $h\in L^2(0,\infty)$ and $E_\infty=\|g\|_2^2+\|h\|_2^2$, then
\[
\sup_{t\ge0}\|\Psi(t)\|_2^2\le E_\infty,\qquad
\|v(0,\cdot)\|_{L^2(0,\infty)}^2\le E_\infty.
\]
If also $m=0$ and $h\in L^\infty(0,\infty)$, then
$\sup_{t\ge0} B_*(t)\le D_\infty^{\rm in} e^{|c|E_\infty/2}$, where $D_\infty^{\rm in}$ is defined as $D_T^{\rm in}$ with the entire time half-line.
\end{corollary}
\begin{proof}
Use \eqref{balance} and monotone convergence for the outgoing flux. With $m=0$ the right side of \eqref{amplitude} is bounded uniformly in $T$ by the asserted constant.
\end{proof}

\subsection{Dependence on the time horizon}
The cutoff constant in \eqref{globalbound} depends on $T$. For fixed $T$ and $c\ne0$, the estimate can grow doubly exponentially in the charge bound $E_T$, since $Q_T$ contains $e^{|c|E_T}$ inside a second exponential. This is a cost of two successive upper estimates. We expect it to overestimate the growth and have no matching lower bound. The following version separates time dependence from cutoff constants.

\begin{corollary}[Growth on successive unit intervals]\label{growth}
There is $C_{s,m}$ independent of $T$, $g$, $h$ and the cubic coefficients such that
\begin{equation}\label{growthbound}
\|\Psi\|_{Y_T^s}\le M_T\exp\!\left(C_{s,m}(1+Q_T)\lceil T\rceil\right).
\end{equation}
For $m=0$ and $h\in L^2(0,\infty)\cap L^\infty(0,\infty)$, $Q_T$ may be replaced by $Q_\infty=A (D_\infty^{\rm in})^2 e^{|c|E_\infty}$. In particular, for $m=0$ and $h\in H^s(0,\infty)$, the full spatial and temporal norm grows at most exponentially in time.
\end{corollary}
\begin{proof}
Divide $[0,T]$ into $n=\lceil T\rceil$ successive intervals $I_j=[t_{j-1},t_j]$ of length at most one. On each interval repeat the two estimates in Theorem~\ref{globalWP} with cutoff horizon $L=1$ in \eqref{integratedhalf}. The same $K_T$ bounds both components on every piece, and the lower-order argument uses only the amplitude bound and the data on that piece. Consequently
\[
\|\Psi\|_{Y_{I_j}^s}\le \Lambda_T\big(\|\Psi(t_{j-1})\|_{H^s}+\|h\|_{H^s(0,T)}\big),
\quad \Lambda_T=C_{s,m}(1+Q_T)e^{C_{s,m}(m+Q_T)}\ge1 .
\]
Set $U_j=\|\Psi\|_{Y_{t_j}^s}$ for $j\ge1$ and $U_0=\|g\|_{H^s}$. By Lemma~\ref{traceglue} and the spatial supremum bound,
$U_j+M_T\le C_s'(1+\Lambda_T)(U_{j-1}+M_T)$, increasing $C_s'$ if needed. Iterate and use $\log(1+\Lambda_T)\le C_{s,m}'(1+Q_T)$ to obtain \eqref{growthbound}. For $m=0$ use the preceding corollary. If $h$ has finite global $H^s$ norm, $M_T$ is uniformly bounded by restriction. The $L^2\cap L^\infty$ assumption alone gives no such control of the higher boundary norm.
\end{proof}

\subsection{Growth for massless phase interactions}
The exponential estimate permits general amplitude exchange. If $m=c=0$, integrating the phases gives considerably more information. A pulse can keep its shape in modulus and still develop rapid oscillations. We quantify the effect both for a snapshot and for a record at a fixed position.

\begin{proposition}\label{polygrowth}
Suppose $m=c=0$, $1/2<s<3/2$, $g\in H^s(\R_+)^2$, $h\in H^s(\R_+)$ and $h(0)=g_1(0)$. Then
\[
 \|\Psi\|_{Y_T^s}\le C(1+T)^{\max(1,s)},\qquad T>0,
\]
where $C$ depends only on $s,a,b$ and upper bounds for the data norms. If $a=0$ the estimate holds with exponent zero. If $a\ne0$ the displayed exponent is optimal on bounded data sets for each of the two suprema defining $Y_T^s$, even for $g=0$. A single smooth compactly supported pulse can produce spatial growth of exact order $t^s$.
\end{proposition}
\begin{proof}
Join the incoming profiles into $p_+(y)=g_1(y)$ for $y\ge0$ and $p_+(y)=h(-y)$ for $y<0$. Matching traces give $p_+\in H^s(\R)$ by Lemma~\ref{truncation} applied to the difference of two extensions. Let $p_-$ be the even extension of $g_2$, bounded in $H^s(\R)$ by the reflection argument in Theorem~\ref{linearWP}. With $y=x-t$, $z=x+t$, integration along the two rays gives
\begin{align*}
 u(x,t)&=p_+(y)e^{i\phi_+(x,t)},&
 \phi_+&=2a\min(x,t)|p_+(y)|^2+b\int_{|y|}^z |p_-(q)|^2\dd q,\\
 v(x,t)&=p_-(z)e^{i\phi_-(x,t)},&
 \phi_-&=2at|p_-(z)|^2+b\int_y^z |p_+(q)|^2\dd q .
\end{align*}
For instance on the incoming ray the opposite intensity is $|p_-(y+2r)|^2$ and the starting time is $\max(0,-y)$. This accounts for both the absolute value in the lower limit and the coefficient $b$.

\smallskip\noindent\emph{A common extension for the two kinds of observation.}
Fix either $t\in[0,T]$ or $x\ge0$ and allow the other coordinate $\xi$ to range over $\R$. Keep $y=x-t$ and $z=x+t$ unchanged in the profiles and in both integrals. Only in the factors $\min(x,t)$ and $t$ preceding the squared profiles replace the free coordinate by its positive part, clipping time also at $T$. This extends the desired slice to the line, avoiding any comparison constant depending on the length of the observation interval.

Each extension has the form $p e^{i\phi}$ with $\phi=\lambda |p|^2+\varpi$. Here $p$ is a translate or reflection of $p_\pm$, $\|\lambda\|_\infty\le 2|a|T$, and $\lambda,\varpi$ have uniformly bounded Lipschitz constants. For $\varpi$ this follows from the bounded integrands and Lipschitz endpoints. Put $\Gamma_T=1+|a|T$. For $s<1$,
\[
 |p(\xi)e^{i\phi(\xi)}-p(\zeta)e^{i\phi(\zeta)}|
 \le C\Gamma_T|p(\xi)-p(\zeta)|+C|p(\zeta)|\min(1,|\xi-\zeta|).
\]
Squaring and integrating against $|\xi-\zeta|^{-1-2s}$ proves the estimate since $\int_0^\infty\min(1,r)^2 r^{-1-2s}\dd r<\infty$. At $s=1$ differentiate directly.

\smallskip\noindent\emph{The fractional part above order one.}
For $1<s<3/2$ put $\rho=s-1$. We first have
$\|\phi'\|_{H^\rho(\R)}\le C\Gamma_T$. Indeed,
$(\lambda|p|^2)'=\lambda'|p|^2+\lambda(|p|^2)'$.
The multiplier $\lambda'$ is constant times an interval indicator, bounded uniformly by Lemma~\ref{truncation}. The bounded Lipschitz multiplier $\lambda$ has norm at most $C\Gamma_T$ by the difference estimate. Differentiation of the integrals gives translated or reflected squared profiles, possibly multiplied by $\operatorname{sgn}(y)$ since $p_-$ is even. The same truncation lemma applies. No jump occurs in the phase at $y=0$.

Set $\Upsilon=p'+ip\phi'$. Since $p$ is bounded and $1/2$-H\"older by its $H^1$ bound, it multiplies $H^\rho$ boundedly (use the difference estimate with $\min(1,r^{1/2})$). Hence
\[
 \|\Upsilon\|_{H^\rho}+\|\phi'\|_{H^\rho}\le C\Gamma_T,\qquad
 \|\Upsilon\|_{2s}+\|\phi'\|_{2s}\le C\Gamma_T
\]
by $2s\le2/(1-2\rho)$ and Sobolev embedding. To retain the fractional power of $\Gamma_T$, let $\mathfrak M$ denote the uncentered Hardy--Littlewood maximal operator on the line. Absolute continuity gives
\[
 |e^{i\phi(\xi)}-e^{i\phi(\zeta)}|
 \le \min(2,|\xi-\zeta|\,\mathfrak M(\phi')(\zeta)).
\]
Use this for the term containing $\Upsilon(\zeta)$ in the difference of $e^{i\phi}\Upsilon$. Integration first in $\xi$ uses
$\int_0^\infty\min(2,r d)^2 r^{-1-2\rho}\dd r=C_\rho d^{2\rho}$ for $d\ge0$. Thus
\begin{align*}
 \|(pe^{i\phi})'\|_{H^\rho}
 &\le C\|\Upsilon\|_{H^\rho}+C\|\Upsilon(\mathfrak M(\phi'))^\rho\|_2\\
 &\le C\Gamma_T+C\|\Upsilon\|_{2s}\|\phi'\|_{2s}^{\rho}\le C\Gamma_T^s ,
\end{align*}
by H\"older's inequality and the maximal theorem. Restricting the extensions proves both bounds, uniformly in the frozen coordinate.

\smallskip\noindent\emph{A single smooth pulse.}
For the lower bound take a real smooth pulse supported inside $(0,1)$, nonzero with nonzero derivative on some subinterval. When $g=0$, $v=0$, regardless of $b$. After reflection and translation the incoming profile for $t>1$ is
\[
 W_t(q)=A_0(q)e^{it\Phi_0(q)},\qquad
 A_0(q)=h(q)e^{-2iaq|h(q)|^2},\qquad \Phi_0(q)=2a|h(q)|^2 .
\]
Its support in $x$ lies in $(t-1,t)$. For $t>2$ its full-line and half-line norms are uniformly equivalent: multiply any extension by a fixed smooth cutoff vanishing on $x\le0$ and equal to one on $x\ge1$. Direct differentiation bounds $\|W_t\|_{H^2}$ by $C(1+t)^2$ and $\|W_t\|_{H^1}$ below by $t\|A_0\Phi_0'\|_2-O(1)$ with positive leading coefficient. The $L^2$ norm is constant. Interpolation between $L^2$ and $H^2$ gives the upper bound $Ct^s$. For $s<1$ use
$\|W_t\|_{H^1}\le\|W_t\|_{H^s}^{1/(2-s)}\|W_t\|_{H^2}^{(1-s)/(2-s)}$.
For $s>1$ interpolate $H^1$ between $L^2$ and $H^s$. Both give the matching lower bound for this pulse. At $x=T-2$, $T>3$, the entire pulse is recorded inside $(0,T)$, with profile $h(q)e^{i(T-2)\Phi_0(q)}$, $q=t-x$. The same proof works with a translated cutoff supported inside the observation interval. This proves sharpness for $s\ge1$ in both norms.

\smallskip\noindent\emph{Uniform sharpness below order one.}
For $s<1$ choose $\chi_{\rm in}\in C_c^\infty(0,1)$ equal to one on an open interval $I$. Set
\[
 h_n(q)=\chi_{\rm in}(q)(1+\varepsilon n^{-s}\cos(nq)),\qquad T_n=n^s.
\]
These inputs stay bounded in $H^s$ by Fourier translation. On $I$ consider the spatial profile at $t=T_n$ in the variable $q=T_n-x$, or the time record at $x=T_n-2$ in $q=t-x$. In both cases the field is $h_n(q)e^{2ia(T_n-d(q))|h_n(q)|^2}$, with $d(q)=q$ or $2$, respectively. Multiplying by $e^{-2ia(T_n-d(q))}$ gives
\[
 e^{4ia\varepsilon\cos(nq)}+O(n^{-s})
\]
uniformly on $I$. Choose a nonnegative test function $\chi_{\rm test}\in C_c^\infty(I)$ of integral one. Pairing with $\chi_{\rm test}(q)e^{-inq}$ tends by periodic averaging to the first Fourier coefficient of $e^{4ia\varepsilon\cos\theta}$, equal to $2ia\varepsilon+O(\varepsilon^2)$, nonzero for fixed sufficiently small $\varepsilon>0$. The combined test including the smooth phase has whole-line $H^{-s}$ norm $O(n^{-s})$ by Fourier translation. Testing any extension and taking the infimum therefore gives a lower bound $c_0 n^s=c_0 T_n$ for each restriction norm. This last argument concerns a bounded family, whereas the preceding pulse is fixed.
\end{proof}

\section{Nonlinear regularity and recovery of the incident signal}\label{sec:nonlinear-recovery}
There are two distinct questions. How smooth is the returning wave when a field is already present? Can the incident signal be recovered when the initial field is zero? Fix $T>0$ and $1/2<s<3/2$. For the second question write
\[
 \mathcal D_s=\{h\in H^s(0,T):h(0)=0\},\qquad
 \mathcal K_s=\{k\in H^{s+1}(0,T):k(0)=k'(0)=0\}.
\]
These are real Banach spaces of complex-valued functions with the indicated Sobolev norms. Complex conjugation in the equation makes this distinction important.

\begin{theorem}[Outgoing regularity and local recovery]\label{nonlineartrace}
Let $a,b,c$ be real, $m\ge0$, $g\in H^s(\R_+)^2$ and $h\in H^s(0,T)$ with $h(0)=g_1(0)$. Then $g_2\in H^{s+1}(\R_+)$ if and only if the outgoing component of the solution of \eqref{nonlinear} satisfies both conditions
\begin{equation}\label{gain}
 v\in C([0,T];H^{s+1}(\R_+)),\qquad
 \sup_{x\ge0}\|v(x,\cdot)\|_{H^{s+1}(0,T)}<\infty .
\end{equation}
With $g_2$ measured in $H^{s+1}$, the map $(g_1,g_2,h)\mapsto v$ is Lipschitz on bounded sets of compatible data in the sum of the two output norms.

Suppose now that $g=0$. Then $\mathcal V(h)=v(0,\cdot)$ maps $\mathcal D_s$ into $\mathcal K_s$.
If $m>0$, $\mathcal V$ is a real-analytic diffeomorphism between neighborhoods of zero in $\mathcal D_s$ and $\mathcal K_s$. For a residual set of inputs in this neighborhood (in particular for arbitrarily small inputs),
\[
 \mathcal V(h)\notin H^{s+1+\epsilon}(0,T)
 \quad\text{for every }\epsilon>0 .
\]
If $m=0$ and $g=0$, $v$ vanishes identically.
\end{theorem}

The regularity assertion holds for large signals. The inverse assertion is local. Its proof will use the linear inverse only after establishing the nonlinear gain. Differentiating the integral for $v$ directly in $x$ would put a derivative on the incoming wave. Instead, we move the entire outgoing ray in the incoming direction, in which the derivative of $u$ is already known.

\subsection{A transport equation for the missing derivative}
Necessity in Theorem~\ref{nonlineartrace} follows at once by taking $t=0$ in the spatial assertion of \eqref{gain}, since $v(\cdot,0)=g_2$. For the converse assume henceforth that $g_2\in H^{s+1}(\R_+)$. We can extend $h$ beyond $T$ by restriction from a whole-line extension and apply Theorem~\ref{globalWP}. Uniqueness makes the solution on $[0,T]$ independent of this choice. Use $Y_I^s$ also for scalar functions with the two norms in Section~\ref{sec:linearIBVP}. Put
\[
 \mathfrak n_1(u,v)=-imv+N_1(u,v),\qquad \mathfrak n_2(u,v)=-imu+N_2(u,v).
\]
Write $\partial_1 \mathfrak n_2,\partial_2 \mathfrak n_2$ for the real differentials in the two complex arguments. These are real-linear maps on $\mathbb C$. Evaluated at the solution, they have entries that are constants plus quadratic expressions. Set
\[
 \mathsf C=\partial_2 \mathfrak n_2(u,v),\qquad f_*=\partial_1 \mathfrak n_2(u,v)[\mathfrak n_1(u,v)].
\]
Here $\mathsf C$ has only quadratic entries since the mass term in $\mathfrak n_2$ contains $u$ alone. Consequently $\mathsf C$ and $f_*$ belong componentwise to $Y_T^s$. The constant part of $\partial_1 \mathfrak n_2$ acts by multiplication on $\mathfrak n_1$.

\begin{lemma}\label{missing}
The equation
\begin{equation}\label{weq}
 D_-w=f_*+\mathsf C w,\qquad w(x,0)=w_0(x):=\mathfrak n_2(g(x))+2g_2^\prime(x)
\end{equation}
has a unique solution in $Y_T^s$. No boundary datum for $w$ is imposed. Moreover $D_+v=w$ in distributions on the open strip. The initial value is suggested by $D_+=D_-+2\partial_x$ and lies in $H^s$ by the extra derivative of $g_2$ and the algebra property of $H^s$.
\end{lemma}
\begin{proof}
\emph{Solving the auxiliary equation.}
For a scalar source $f$ write
\[
 (\mathsf P f)(x,t)=\int_0^t f(x+t-r,r)\dd r .
\]
This is the outgoing component of Theorem~\ref{linearWP} with mass zero, zero data and source $(0,f)$. Thus on an interval $I=[d,d+\ell]$ of length $\ell\le1$, with $\mathsf P_d$ integrating from $d$, we have
\[
 \|\mathsf P_d f\|_{Y_I^s}\le C_s\ell^{\beta_s}\|f\|_{Y_I^s}.
\]
We start with $w_0$ at $d=0$. The free term $w(x+t-d,d)$ has norm at most $C_s\|w(\cdot,d)\|_{H^s}$ by the same theorem. The algebra estimate of Section~\ref{part5} bounds multiplication by $\mathsf C$ by $C_s\|\mathsf C\|_{Y_T^s}$. Choose $\ell$ so that $C_s\ell^{\beta_s}\|\mathsf C\|_{Y_T^s}\le1/2$, with the product constant included. The integral equation
\[
 w(x,t)=w(x+t-d,d)+\mathsf P_d(f_*+\mathsf C w)(x,t)
\]
is a contraction on each such interval. A finite iteration and Lemma~\ref{traceglue} give a global solution and a bound
\begin{equation}\label{wbound}
 \|w\|_{Y_T^s}\le C(s,T,\|\mathsf C\|_{Y_T^s})\big(\|w_0\|_{H^s}+\|f_*\|_{Y_T^s}\big).
\end{equation}
In fact each step bounds the new norm by twice the free and forcing bounds, and the right endpoint supplies the next initial norm. For two solutions the initial difference is $\Delta w_0$ and the new source in their difference equation is $\Delta f_*+(\Delta \mathsf C)\widetilde w$, with coefficient $\mathsf C$ on $\Delta w$. Thus \eqref{wbound} also gives Lipschitz dependence on bounded sets of coefficients and sources.

\smallskip\noindent\emph{Identifying the derivative.}
To avoid assuming the regularity sought, let $z^\delta(x,t)=z(x+\delta,t+\delta)$ and $\nabla_\delta z=(z^\delta-z)/\delta$ for $0<\delta<T$ and $0\le t\le T-\delta$. The incoming equation gives
\[
 \nabla_\delta u(x,t)=\int_0^1 \mathfrak n_1(\Psi(x+\lambda\delta,t+\lambda\delta))\dd\lambda.
\]
Thus $\nabla_\delta u\to \mathfrak n_1$ uniformly on the shortened strip. Indeed the time trajectory is uniformly continuous into $H^s$ and has bounded image there. The spatial embedding into bounded H\"older functions of any order $0<\alpha<s-1/2$ then provides a common modulus of continuity in $x$.

For the outgoing equation split the translated ray at time $\delta$. A change of variable in its remaining integral gives exactly
\[
 \nabla_\delta v(x,t)=\frac{v(x+t+\delta,\delta)-g_2(x+t)}{\delta}
 +\mathsf P\big(B_\delta \nabla_\delta u+\mathsf C_\delta \nabla_\delta v\big)(x,t),
\]
where $B_\delta,\mathsf C_\delta$ are the averages of $\partial_1\mathfrak n_2,\partial_2\mathfrak n_2$ on the segment from $\Psi$ to $\Psi^\delta$. With $\xi=x+t$ the endpoint term is exactly
\[
 \frac{g_2(\xi+2\delta)-g_2(\xi)}{\delta}
 +\frac1\delta\int_0^\delta \mathfrak n_2(\Psi(\xi+2\delta-r,r))\dd r .
\]
The first quotient is twice a local average of $g_2'$, uniformly continuous since $g_2'\in H^s$. The integral average converges uniformly to $\mathfrak n_2(g(\xi))$ by the common modulus established above. Thus the endpoint tends uniformly to $w_0(x+t)$. In particular, no derivative of $g_1$ is required.

Uniform continuity gives $B_\delta \nabla_\delta u\to f_*$ and $\mathsf C_\delta\to \mathsf C$ uniformly. Subtract the integral equation for $w$. With $\epsilon_\delta(t)=\|\nabla_\delta v(\cdot,t)-w(\cdot,t)\|_\infty$ we obtain
\[
 \epsilon_\delta(t)\le o(1)+C\int_0^t \epsilon_\delta(r)\dd r,
 \qquad 0\le t\le T-\delta ,
\]
where the error includes $T\|\mathsf C_\delta-\mathsf C\|_\infty\|w\|_\infty$. Gronwall gives convergence to $w$. Testing the difference quotient against compactly supported smooth functions identifies its distributional limit as $D_+v$ on the open strip, since each test support lies below $T-\delta$ for small $\delta$. The continuous representatives extend the resulting slice identities to the endpoints as detailed below.
\end{proof}

\subsection{Regularity, local inversion and individual sharpness}
\begin{proof}[Proof of Theorem~\ref{nonlineartrace}]
Combining the two characteristic derivatives gives
\begin{equation}\label{vder}
 v_t=\tfrac12(w+\mathfrak n_2),\qquad v_x=\tfrac12(w-\mathfrak n_2).
\end{equation}
Both right sides are in $Y_T^s$. They are continuous, so integration on interior line segments and passage to the boundary by continuity give the derivative identities on each slice. In particular $v(0,0)=g_2(0)$ and $v_t(0,0)=g_2^\prime(0)+\mathfrak n_2(g(0))$. The norm $\|v(\cdot,t)\|_{H^{s+1}}$ is controlled by $\|v(\cdot,t)\|_{L^2}+\|v_x(\cdot,t)\|_{H^s}$, and the analogous temporal estimate holds at each $x$. The derivative characterization of Sobolev norms on the half-line and on the fixed interval $(0,T)$ proves \eqref{gain}, including spatial norm continuity by applying the characterization to differences at two times. At the boundary
\[
 v(0,t)=g_2(0)+\tfrac12\int_0^t(w+\mathfrak n_2)(0,r)\dd r .
\]
Theorem~\ref{globalWP}, the polynomial estimates for $w_0,\mathsf C,f_*,\mathfrak n_2$, and \eqref{wbound} for differences prove the asserted bounded-set Lipschitz estimate.

For the rest of this proof set $g=0$. The corner identities give $\mathcal V(h)\in\mathcal K_s$. Denote by $\mathcal E_T$ the solution operator on the entire interval from Corollary~\ref{refinedlinear}. It is bounded for sources in $Y_T^s$ since $Z_\rho$ is bounded by the $Y_T^s$ norm. Write the nonlinear equation as
\[
 \Psi=\mathcal E_T[0,h;0]+\mathcal E_T[0,0;N(\Psi)] .
\]
The right side is real analytic in $(h,\Psi)$ and its derivative in $\Psi$ at zero vanishes. The real analytic implicit function theorem gives analytic dependence of $\Psi$ near zero in $Y_T^s$. Likewise $\mathsf P$ is bounded on $Y_T^s$ by the massless case of the integrated estimate. The equation $w=\mathsf P(f_*+\mathsf C w)$ gives analytic dependence of $w$ since $\mathsf C(0)=0$. The boundary integral above is a bounded linear primitive from $H^s(0,T)$ to $H^{s+1}(0,T)$ including its zero initial value. Thus $\mathcal V$ is analytic into the closed subspace $\mathcal K_s$.

Linearization at zero removes all cubic terms. By the continuous embedding into $H^s$ the derivative just obtained coincides with $\mathcal R_{m,T}$, now as a map into $\mathcal K_s$. For $m>0$ this derivative is an isomorphism by Corollary~\ref{inverse}. The inverse function theorem proves the local assertion. In particular the derivative of the nonlinear inverse at zero is $k\mapsto (2i/m)k'-\mathcal R_{m,T}k$.

Finally, the image of a neighborhood of zero contains a ball about zero in $\mathcal K_s$. For each integer $n\ge1$, the intersection of $\mathcal K_s$ with $H^{s+1+1/n}(0,T)$ is meagre in $\mathcal K_s$. Indeed it is covered by the closures, in $\mathcal K_s$, of its higher-norm balls of positive integer radii. These closures are compact by Rellich compactness and have empty interior since $\mathcal K_s$ is infinite dimensional. By the Baire theorem arbitrarily small records avoid the union over $n$. The complement of the union is residual in the open image neighborhood. Its preimage under the local homeomorphism is residual in the input neighborhood and is dense there. This is a statement about individual records, stronger than failure of a uniform estimate. For $m=0$ the equation for $v$ has zero right side at $v=0$ for every $u$, so characteristic uniqueness gives $v=0$.
\end{proof}

\begin{remark}
For a prescribed record close to zero the inverse is unique among nearby inputs. The proof gives no global injectivity assertion. In particular the high-frequency attenuation in Figure~\ref{fig:reflection} describes the linearization. The nonlinear return cannot in general be represented by a scalar Fourier multiplier.
\end{remark}

\subsection{How small must the measured signal be?}
A bound for the time primitive controls the cost of passing from the differentiated record to the record itself. We give the estimate in restriction norms so that the dependence on $T$ is explicit.

\begin{lemma}[Time primitive]\label{time-primitive}
For $T\ge1$, $1/2<s<3/2$ and $f\in H^s(0,T)$,
\[
 \left\|\int_0^{\,\cdot} f(r)\dd r\right\|_{H^{s+1}(0,T)}
 \le C_s(1+T)\|f\|_{H^s(0,T)} .
\]
\end{lemma}
\begin{proof}
Extend $f$ to $F$ on $\R$ with at most twice its norm and set $P(t)=\int_0^t F(r)\dd r$. Choose a smooth cutoff $\eta_T$ equal to one on $[0,T]$, supported in $(-1,T+1)$, with fixed smooth transitions on the two outer unit intervals. Cauchy--Schwarz gives
$\|\eta_T P\|_2\le (T+2)\|F\|_2$.
In $(\eta_T P)'=\eta_T F+\eta_T'P$ the first term is bounded uniformly in $H^s$ by $C_s\|F\|_{H^s}$, by the uniform derivative bounds on the cutoffs and interpolation between $L^2$ and $H^2$. For the second term let $j=\lceil s\rceil$. Its $H^j$ norm is bounded by
\[
 C\big((1+T)^{1/2}\|F\|_2+\|F\|_{H^{j-1}}\big).
\]
Indeed, undifferentiated $P$ is bounded by $(1+T)^{1/2}\|F\|_2$ on the two transitions of total length two, and every derivative of $P$ there is $F$ or $F'$. Since $j-1\le s$, the derivative characterization of $H^{s+1}(\R)$ gives the claim by restriction. The same proof works for $0<T<1$.
\end{proof}

\begin{proposition}[Quantitative local recovery]\label{radius}
Suppose $g=0$ and $m>0$. There is a constant $K\ge1$ depending only on $s,m,T,A$ such that, with
\[
 d=\frac{1}{8K^3},\qquad d_{\rm out}=\frac{1}{16K^4},
\]
the map $\mathcal V$ is injective on the closed $d$-ball about zero in $\mathcal D_s$. Every $k\in\mathcal K_s$ with $\|k\|<d_{\rm out}$ comes from a unique input in that ball, and this input depends real analytically on $k$. One may take $K=C\exp(C\lceil T\rceil)$ with $C$ depending only on $s,m,A$.
\end{proposition}
\begin{proof}
Use the sum norm for $X=(\Psi,w)$ in the product of the two $Y_T^s$ spaces with zero initial traces. The equations just used have the form
\[
 X=\mathsf B h+\mathsf Q(X),\qquad
 \mathcal V(h)=\mathsf H X+\mathsf N(X).
\]
Indeed, the only linear term in $f_*$ is $-m^2v$. Substitute the equation for $\Psi$ into this term alone in the formula for $w$. Thus $\mathsf B h$ consists of the linear solution and $-m^2\mathsf P$ applied to its second component. The remaining terms $\mathsf Q$ are cubic and quintic. In the boundary primitive $\mathsf H$ integrates $(w-imu)/2$ and $\mathsf N$ integrates $N_2/2$, both at $x=0$. Their values lie in $\mathcal K_s$ by the zero initial traces, and $\mathsf H\mathsf B=\mathcal R_{m,T}$.

Choose $K\ge1$ bounding the operator norms of $\mathsf B,\mathsf H,\mathcal R_{m,T}^{-1}$ and such that on every ball of radius $r\le1$ centered at zero,
\[
 \operatorname{Lip}(\mathsf Q)+\operatorname{Lip}(\mathsf N)\le Kr^2.
\]
Such a $K$ depends only on $s,m,T,A$ by the polynomial estimates. Take
\[
 r=(4K^2)^{-1},\qquad d=r/(2K).
\]
For $\|h\|\le d$ the first equation contracts the closed $r$-ball into itself and $h\mapsto X$ has Lipschitz constant at most $2K$. Hence
\[
 \operatorname{Lip}_{\|h\|\le d}
 (\mathcal R_{m,T}^{-1}\mathcal V-\mathrm{Id})
 \le 2K^4r^2=1/8
\]
by applying $\mathcal R_{m,T}^{-1}$ to $\mathsf H\mathsf Q+\mathsf N$. This proves injectivity on the stated ball. Subtracting this remainder from $\mathcal R_{m,T}^{-1}k$ gives a contraction on the closed $d$-ball whenever $\|k\|<d/(2K)$. The derivatives of both contraction equations are invertible after moving the contraction term to the left, giving analytic dependence throughout these open balls.

For fixed $s,m,A$ one may take $K=C\exp(C\lceil T\rceil)$. Indeed, the short-time linear estimate and Lemma~\ref{traceglue} give at most a fixed factor per unit interval for $\mathcal E_T$ and $\mathsf P$, as in Corollary~\ref{growth}. Lemma~\ref{time-primitive} supplies the factor $C_s(1+T)$ for the two boundary primitives, and Corollary~\ref{inverse} bounds the linear inverse uniformly. The coefficients of the polynomial maps require only finite sums and products of these bounds and the uniform algebra constants. Increasing $C$ proves the asserted choice of $K$.
\end{proof}

These radii are sufficient for reconstruction. Their exponential decrease with the observation time leaves open how the largest possible neighborhood depends on $T$.

\subsection{Boundary feedback}
For a reflecting law $u(0,t)=\alpha v(0,t)+h(t)$ with constant complex $\alpha$, the boundary flux in \eqref{moving} becomes
\[
 j(0,t)=-(1-|\alpha|^2)|v(0,t)|^2+
 2\operatorname{Re}(\alpha v(0,t)\bar h(t))+|h(t)|^2 .
\]
For $|\alpha|<1$, completing the square gives $j(0,t)\le |h(t)|^2/(1-|\alpha|^2)$. This supplies a charge bound for any sufficiently regular solution. At $|\alpha|=1$ the homogeneous law conserves charge, but the mixed term for nonzero input cannot be absorbed by this argument. In either case the starting amplitude on an incoming ray now depends on the outgoing trace. A separate boundary construction and amplitude estimate would be needed to extend our well-posedness theorem.

\section*{Acknowledgments} 
Parts of this work were carried out during the Ph.D. studies of the first author at the University of Illinois Chicago. H. Babaei was partially supported by the UIC Graduate College Award for Graduate Research. B. Zhang is partially supported by the Taft Research Center at the University of Cincinnati.

\section*{AI Declaration}  
The authors acknowledge the use of AI tools in the preparation of this paper. They were used to convert notes into LaTeX codes, checking estimates, and produce figures in the manuscript.

\linespread{0.98}\selectfont

\end{document}